\documentclass[11pt]{article}
\usepackage{amsmath,amssymb,amsthm,booktabs,tikz}
\counterwithin{table}{section}

\usepackage{hyperref}

\usepackage[a4paper,inner=28mm,outer=28mm,top=25mm,bottom=27mm]{geometry}
\usepackage{needspace}
\usepackage{url}
\newtheorem{theorem}{Theorem}
\newtheorem{lemma}{Lemma}[section]
\newtheorem{proposition}[lemma]{Proposition}
\newtheorem{corollary}[lemma]{Corollary}
\DeclareMathOperator{\Av}{Av}
\newcommand{\tablehead}[2]{\refstepcounter{table}\label{#1}{\bfseries Table~\thetable.} #2\par\nobreak}
\newcommand{\digest}[1]{\par{\small\ttfamily #1\par}}
\newcommand{\key}[1]{\textbf{#1}\enspace}
\newcommand{\pre}{\operatorname{pre}}
\newcommand{\low}{\operatorname{low}}
\newcommand{\av}{\Av}
\newcommand{\nv}{\varnothing}

\newcommand{\El}{\mathcal E}
\newcommand{\zsum}{\sum_{a+b=m-1}}
\begin{document}
\begin{center}
{\LARGE\bfseries Growth and Record Statistics of\\[3pt]
\(1324\)-Avoiding Permutations\par}
\medskip
{\large Igor Kleiner\textsuperscript{1,2} \quad and \quad Toufik Mansour\textsuperscript{1}\par}
\smallskip
{\small
\textsuperscript{1}Department of Mathematics, University of Haifa, 3103301 Haifa, Israel\\
\textsuperscript{2}HIT -- Holon Institute of Technology, Holon, Israel\par}
{\footnotesize\ttfamily igkleiner@gmail.com\qquad tmansour@univ.haifa.ac.il\par}
\end{center}

\begin{abstract}
The growth rate of \(1324\)-avoiding permutations is at most \(10^{12}/77741150041\approx12.863200499\). We encode a permutation by two words, one in position order and one in value order. In each word we track values left unused at successive minima and repeat the test after rotating the plot. A conditional covariance inequality reduces the four tests to a \(2500\)-state transfer-matrix bound, verified in exact arithmetic. For the length generating function \(T\) with radius \(R\), counting staircase griddings sharpens B\'ona's bound \(T(R)\le2\) to \(T(R)\le3/2-R(C(R)-1)^2<1.49933\), where \(C\) is the Catalan series.

For each fixed number of right-to-left maxima the length generating function lies in \(\mathbb Q(t,C(t))\). We give explicit formulas for three and four maxima, with proofs in Appendix~A. For integers \(k_n\to\infty\) with \(k_n=o(n)\), the counts with exactly and at most \(k_n\) maxima have the same \(n\)-th root limit, approximately \(4.802619\). If each left-to-right minimum is given weight \(p>0\), the corresponding weighted sums have \(n\)-th root limit \(x_p^{-2}\), where \(0<x_p<1\) and \(p=2(1-x_p)^3/(x_p^2(2-x_p))\). Let \(b_n\) count \(1324\)-avoiding involutions of length \(n\). By giving the two cells of a domino different weights we obtain \(\limsup_{n\to\infty} b_n^{1/n}\le476/129<3.69\).
\end{abstract}

\section{Introduction and preliminaries}\label{sec:intro}
The \emph{standardization} of a word of distinct entries replaces each entry by its rank. A permutation \(\pi=\pi_1\cdots\pi_n\) contains a pattern if a subsequence standardizes to it. Thus \(\pi\) avoids \(1324\) if no \(i<j<k<l\) satisfy \(\pi_i<\pi_k<\pi_j<\pi_l\). Write \(|w|\) for the length of a word, \(\Av_n(\sigma)\) for the length-\(n\) permutations avoiding \(\sigma\), and \(\Av(\sigma)=\bigcup_{n\ge0}\Av_n(\sigma)\). Put
\[
 a_n=|\Av_n(1324)|,\qquad T(t)=\sum_{n\ge0}a_nt^n,\qquad a_0=1.
\]
The limit \(L_{1324}=\lim_{n\to\infty}a_n^{1/n}\) exists (see Section~2.3), but its value is unknown. By analysing the series through length fifty, Conway, Guttmann and Zinn-Justin \cite{CGZJ} estimate \(L_{1324}\) to be about \(11.60\). Earlier upper bounds include \(16\) \cite{CJS}, \(13.73719\) \cite[Corollary~4.6]{Bona} and \(27/2\) \cite{bbep}. In recent preprints Brignall \cite[Theorem~5.4]{Brig} gives \(13.167248\) and Norton \cite{Nort} raises the lower bound of \(10.271012\) in \cite{bbep} to \(10.412263\).

Frazier \cite{Fra} tracks additional extrema in a shuffle automaton. The provisional entries in \cite{registry} include higher-moment bounds of Gu \cite{Gu} and Kawane \cite{Kawane}, the latter giving \(10.7255\le L_{1324}<12.9314\). Two unrefereed certificates give smaller upper bounds. Wright \cite{Wright} reports \(L_{1324}<12.92543\) using a seventh moment, and Sonny \cite{Sonny} reports \(L_{1324}<12.8971\) using a joint \(L^7\) operator on pairs of words.

Our first result is \(L_{1324}\le 10^{12}/77741150041\approx12.863200499\) (Theorem~\ref{th:growth}). In B\'ona's encoding \cite{Bona}, a left minimum starts a segment in each of two words. One segment specifies positions to be filled and its partner supplies possible values. If two values are available and only one is used, the other may still be available several minima later. We bound this reserve in each word and repeat the argument after rotating the plot, as suggested by B\'ona's dual restrictions.

To bound the joint weight of the four tests, we fix the record letters and use independent geometric gap counts. In certain gaps we also fix which letters occur, leaving their positive multiplicities random. The forward and rotated success indicators then have nonpositive conditional covariance (Lemma~\ref{lem:separate}). By symmetry and Cauchy--Schwarz it suffices to count two copies of the forward tests. A positive vector for a \(2500\)-state matrix certifies convergence at \(t=77741150041/10^{12}\).

An inversion is a pair \(i<j\) with \(\pi_i>\pi_j\). If the number of avoiders were nondecreasing in \(n\) at every fixed inversion count, this would give \(L_{1324}\le e^{\pi\sqrt{2/3}}\approx13.002\) \cite[Theorem~17]{CJS}. Linusson and Verkama \cite{LV} and Meng \cite{Meng} establish monotonicity in growing ranges. Our bound is smaller and does not require the conjecture.

At the radius \(R=1/L_{1324}\), B\'ona \cite[Theorem~1.1]{BonaNR} proved \(T(R)\le2\) and deduced nonrationality. We show that the output permutation in his two-list construction, together with the cell sizes, determines both lists and their cell assignments. Cutting the staircases at separated joins gives \(T(R)\le3/2\). A second gridding for certain \(213\)-avoiders yields the strict improvement in Proposition~\ref{prop:critical}.

Plot \(\pi_i\) at \((i,\pi_i)\), with positions to the right and values upwards. A \emph{left-to-right minimum} (left minimum) has no point strictly southwest of it. A \emph{right-to-left maximum} (right maximum) has none strictly northeast. Let \(m(\pi),r(\pi)\) count them (zero for the empty permutation). A point of both types is a \emph{double record}. In \(231\) the left minima have values \(2,1\) and the right maxima have values \(3,1\). Given the middle pair of a \(1324\) occurrence, its endpoints may be chosen among these records.

Bevan \cite{Bevan2015} asked about typical proportions of these records. We study avoiders with few right maxima. The points southwest of each such maximum avoid \(132\). The Catalan series
\[
 C(t)=\frac{1-\sqrt{1-4t}}{2t},\qquad C(0)=1,
\]
counts \(132\)-avoiders. Splitting at the maximum gives \(C=1+tC^2\), since every entry on the left exceeds every entry on the right. For one right maximum the series is \(tC\). For any fixed number of maxima, the overlaps of the successive \(132\)-avoiders lead to a series in \(\mathbb Q(t,C)\) (Theorem~\ref{th:fixed}). When \(k_n\to\infty\) and \(k_n=o(n)\), the word pairs of Section~\ref{sub:words} give an upper bound for at most \(k_n\) maxima. Two chains joined at a common overlap, followed by a decreasing suffix, give the matching rate for exactly \(k_n\) maxima, even with weight \(p^{m(\pi)}\) for fixed \(p>0\) (Theorem~\ref{th:sparse}).

If \(\pi=\pi^{-1}\), the two sides of the diagonal determine one another. Two successive deletions lead to a diagram with two cells, called a domino. Giving the cells different weights improves the upper bound of just under \(4.84\) in \cite{bhpv} to \(476/129<3.69\) (Theorem~\ref{th:inv}).

In the \emph{skew sum} \(\alpha\ominus\beta\), the entries of \(\alpha\) precede and exceed those of \(\beta\). Cutting at every skew-sum cut decomposes a nonempty permutation uniquely into \emph{skew-indecomposable} components (nonempty words with no such cut). Reverse complementation reverses the entries and replaces \(i\) by \(n+1-i\). Both reverse complementation and inversion preserve \(1324\)-avoidance. For a series \(F(t)\), write \([t^n]F(t)\) for the coefficient of \(t^n\).

Section~\ref{sub:sparse} uses the encoding of Section~\ref{sub:words}; otherwise Sections~2--4 may be read independently. Appendix~\ref{app:formulas} proves the formulas for three and four maxima; Appendix~\ref{app:computations} gives computational details.

\section{Growth and the value at the radius of convergence}\label{sec:growth}

We prove Theorem~\ref{th:growth} in Sections~2.1--2.3 by counting pairs of words subject to four restrictions.

\begin{theorem}\label{th:growth}
Put \(u_0=278821/10^6\). Then \(T(u_0^2)<\infty\), and the growth rate of the full class satisfies
\[
 L_{1324}=\lim_{n\to\infty}a_n^{1/n}\le u_0^{-2}
 =\frac{10^{12}}{77741150041}=12.863200498997\ldots .
\]
\end{theorem}

\Needspace{9\baselineskip}
\subsection{Two words and four tests}\label{sub:words}
\begin{figure}[htbp]
\centering
\begin{tikzpicture}[x=.45cm,y=.45cm, every node/.style={font=\small}]
 \draw[gray!45,step=1] (.5,.5) grid (7.5,7.5);
 \draw[->] (.5,.5)--(8,.5) node[right]{position};
 \draw[->] (.5,.5)--(.5,8) node[above]{value};
 \foreach \i in {1,...,7}{
  \node[below] at (\i,.5){\(\i\)};
  \node[left] at (.5,\i){\(\i\)};
 }
 \draw[densely dashed,thick] (4.5,.5)--(4.5,7.5);
 \draw[densely dashed,thick] (.5,2.5)--(7.5,2.5);
 \foreach \X/\Y/\lab in {1/3/A,2/4/B,3/7/D,4/5/C,5/1/A,6/2/B,7/6/D}{
  \fill (\X,\Y) circle (2pt);
  \node[above right,inner sep=1pt,fill=white] at (\X,\Y){\(\lab\)};
 }
 \node[anchor=west,align=left] at (9,5.6){Position order:\\[2pt]\(w=ABDC\,|\,ABD\)};
 \node[anchor=west,align=left] at (9,3.2){Value order:\\[2pt]\(v=AB\,|\,ABCDD\)};
\end{tikzpicture}
\caption{Encoding of \(3475126\) in position order and in value order. Dashed lines mark the cuts immediately before the minima in the two readings.}
\label{fig:words}
\end{figure}
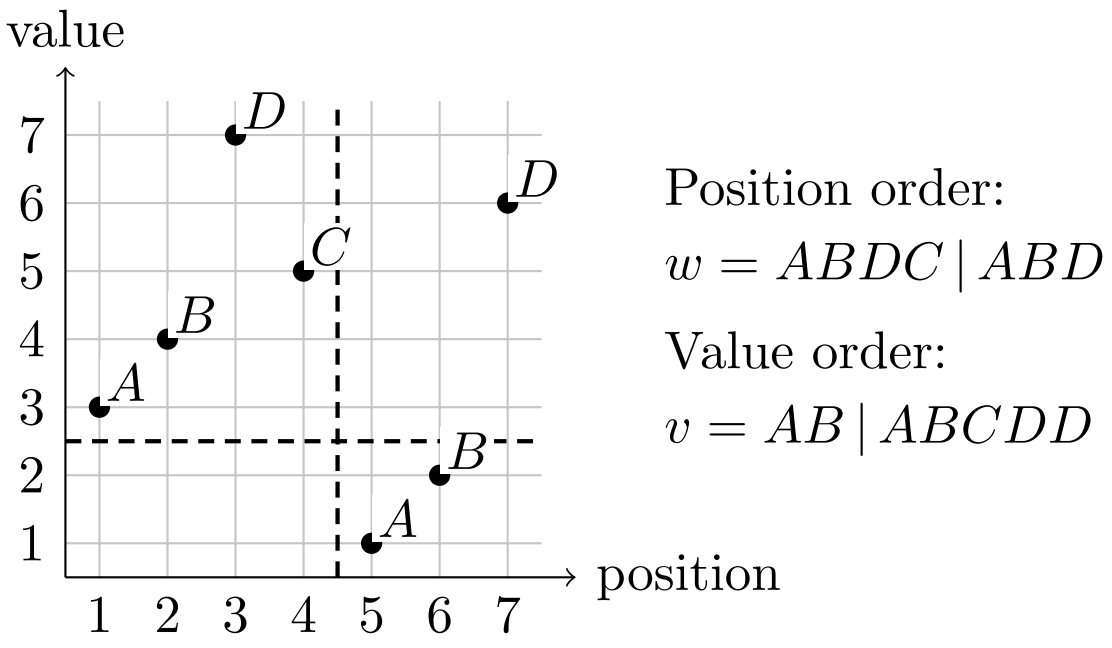

Following B\'ona \cite[Theorem 2.3 and \S3.1]{Bona}, scan from left to right. Colour each entry red unless it would complete a red \(132\) or follows a smaller blue entry. In either case colour it blue. After the scan, colour blue every right maximum which is not a left minimum. Give the left minima label \(A\), the other red entries label \(B\), the remaining right maxima label \(D\), and the other blue entries label \(C\). Thus a double record has label \(A\). Let \(w\) and \(v\) be the label words in position order and in increasing order of value, respectively. In Figure~\ref{fig:words}, the minima of \(3475126\) are \(3,1\) and its maxima are \(7,6\). Value \(5\) is blue because \(3,7,5\) would form a red \(132\). We obtain \(w=ABDCABD\) and \(v=ABABCDD\). The cuts mark the starts of the segments used below.

\emph{Colour properties.} Every left minimum is red, since both rules for blue require a smaller preceding entry. The red subword avoids \(132\), and no blue point lies southwest of a red point. The latter property survives the final recolouring because a right maximum has no point northeast of it. To check blue avoidance before recolouring, suppose \(x,y,z\) is a blue \(213\), with \(y<x<z\). Start at \(y\) and follow earlier smaller blue entries backwards until reaching an entry \(c\le y\) with earlier red entries \(a,b\) satisfying \(a<c<b\). Avoidance applied to \(a,b,c,z\) forces \(b>z\). Since \(x\) is blue and \(b>x\) is red, \(b\) precedes \(x\). Now \(a,x,y,z\) is a \(1324\). A newly blue right maximum in a \(213\) must be its last entry. The first two entries were originally blue, since both have a larger entry after them. The last entry would thus have been blue already.

Every \(B\) lies northeast of an \(A\), and every \(C\) southwest of a \(D\). Indeed the minimum on the left of the former and the maximum on the right of the latter provide such points. A double record is incomparable with every other point in the southwest order. If \(C,B\) were consecutive in position order, the \(C\) would lie above the \(B\). An \(A\) smaller than the \(B\) and preceding it, together with a \(D\) larger than the \(C\) and following it, would complete a \(1324\). Transposition gives the same exclusion in value order, since \(1324\) is self-inverse and the geometric properties just used are symmetric in the two coordinates.

\emph{Recovery.} Match the positions of the \(A\)'s to their values in decreasing order, and do the same for \(D\). Reading from the left, fill each \(B\) with the least unused \(B\)-value above the current minimum. Passing over a smaller available value would complete a red \(132\) when that value was used. Reading from the right, fill each \(C\) with the greatest unused \(C\)-value below the most recently encountered \(D\)-value. Skipping a larger available value would produce a blue \(213\). These choices are forced on the image of the encoding, so the map is injective.

Cut each word just before every \(A\), ignoring any prefix before the first \(A\). If there are \(a\) such segments, the \(i\)th segment of \(w\) and the \((a+1-i)\)th of \(v\) start at the same point, since the left minima decrease. We call them \emph{partners}. The \emph{body} of a segment \(X\) consists of the letters after its initial \(A\). Let \(\ell(X)\) be the length of its initial run of \(B\)'s and \(m(X)\) the total number of \(B\)'s in it. A body consisting entirely of \(B\)'s, possibly empty, is \emph{pure}.

In Figure~\ref{fig:words}, \(ABD\) in \(w\) pairs with \(AB\) in \(v\) at value \(1\). The \(B\) in \(ABD\) lies below the preceding \(C\) of value \(5\) by the colour rule. A value above \(3\) would complete a \(1324\) with \(3,5,6\). Thus the partner must supply a value in \((1,3)\), here \(2\). Unused values may remain available at later minima.
\Needspace{14\baselineskip}
\begin{lemma}[The reserve test]\label{lem:reserve}
Let \(\pi\) avoid \(1324\). Colour its points red and blue so that the red points avoid \(132\), the blue points avoid \(213\), and no blue point is southwest of a red point. Suppose that every left minimum which is not a double record is red and every right maximum which is not a double record is blue. Label red left minima \(A\), blue right maxima \(D\), and the other red and blue points \(B\) and \(C\), respectively. Thus a double record is labelled \(A\) or \(D\) according to its colour.

Both label words pass the following test. Read the segments in order, starting with no active reserve. A segment ending in \(C\) activates the reserve at zero for the next segment. Whenever the reserve \(s\) is active, the current segment \(X\) and its partner \(Y\) satisfy
\begin{equation}\label{eq:stock}
 \ell(X)\le s+m(Y).
\end{equation}
After this comparison a pure body leaves reserve \(s+m(Y)-m(X)\), an ending \(C\) resets it to zero, and every other ending deactivates it. While inactive, the test makes no comparison.
\end{lemma}
\begin{proof}
Consider a segment \(X\) reached with an active reserve in position order. Let \(c\) be the value of the last terminal \(C\) before \(X\). The largest value \(d\) to its right exceeds \(c\) and is a right maximum labelled \(D\). No double record lies between them, since it would be smaller than \(c\) and larger than \(d\). The last left minimum before \(c\) cannot be double, for then the very next point would be a left minimum, and \(c\) is not one. Hence this minimum, of value \(a_*\), starts the segment ending at \(c\).

Suppose \(X\) starts with value \(a\). The intervening pure segments and the initial run of \(B\)'s in \(X\) contain no \(D\), so \(d\) follows that run and all intervening left minima are labelled \(A\). Each value \(b\) in the run satisfies \(a<b<c\) by minimality of \(a\) and the colour condition. If \(b>a_*\), then \(a_*,c,b,d\) form a \(1324\). Thus every such \(b\) belongs to \((a,a_*)\).

Let \(a'\) be the preceding \(A\)-value. We show by induction over the pure segments since \(c\) that at most \(s\) unused \(B\)-values lie in \((a',a_*)\). Initially \(a'=a_*\) and \(s=0\). No earlier \(B\) lies in \((a,a')\), since the minimum when it was read was at least \(a'\). The partner \(Y\) contains this new interval in value order and hence supplies at most \(m(Y)\) further values. This proves \eqref{eq:stock}. If the body is pure, all its \(m(X)\) values have just been used in \((a,a_*)\), leaving at most \(s+m(Y)-m(X)\) for the next step. A terminal \(C\) starts the induction afresh. Transposition proves the assertion in value order, since \(1324,132,213\) are self-inverse and the colour condition is symmetric in the coordinates.
\end{proof}
We call these the two \emph{forward tests}. Rotating the plot through \(180^\circ\) reverses both words. Exchange \(A\) with \(D\) and \(B\) with \(C\). This exchanges the record types and interchanges red \(132\)-avoidance with blue \(213\)-avoidance, preserving the colour condition and \(1324\)-avoidance. Double records now have label \(D\), as allowed in Lemma~\ref{lem:reserve}. Its two tests on the resulting words are the \emph{rotated tests}. The reserve extends the adjacent-segment restrictions of B\'ona \cite[Lemmas 3.1 and 4.1]{Bona}.

\subsection{Truncation and conditional separation}\label{sub:truncation}
To count word pairs with finitely many states, replace each of \(\ell,m\) by its minimum with \(6\). Classify a body by its capped counts and an ending \(P,C,I\) according as it is pure, ends in \(C\), or neither. Write \(\tau\) for this category. The states are \(0,1,2,3,\top\), with \(\top\) denoting a forgotten bound and serving as the initial state. Given state \(s\), category \(\tau\) and partner \(\sigma\), put \(b=m(\sigma)\).
\begin{enumerate}
\item Reject if \(s\ne\top,\ b<6,\ \ell(\tau)>s+b\).
\item After a successful comparison, return \(0\) for ending \(C\). For ending \(P\), if \(s\ne\top\) and \(b,m(\tau)<6\), return \(s+b-m(\tau)\) when this is at most \(3\). In every other case return \(\top\).
\end{enumerate}
Write the result as \(\delta(s,\tau,\sigma)\). We stop the scan at the first rejection. For a pure body \(\ell=m\), so a retained residual is nonnegative. Every comparison that can cause rejection uses an exact supply and a lower bound on the request. Along any scan that passes the full test, induction shows that the state is either the exact reserve or \(\top\), so truncation only relaxes the test. For \(s=1,b=2\), a pure body with \(\ell=m=2\) leaves reserve \(1\), a request \(\ell=4\) is rejected, and an \(I\)-body with \(\ell=2\) sends the state to \(\top\). If we order rejection below \(0\) and \(\top\) above \(3\), the output is nondecreasing in the supply and input state. Changing the ending to \(C\) can only lower it.

Give each letter weight \(u\), \(0<u<1\). The letters \(A,D\), called \emph{anchors}, form the \emph{skeleton}. Each gap \(g\) before, between or after the anchors has the form \(B^{b_g}C^{c_g}\), since \(CB\) is forbidden. For instance, the \(DA\)-gap in \(ABDCABD\) has \(b_g=0,c_g=1\).

For a fixed skeleton, normalizing each gap by its total weight \(\sum_{i,j\ge0}u^{i+j}=(1-u)^{-2}\) gives independent geometric counts. For \(l\ge0\),
\[
 \Pr(b_g=l)=\Pr(c_g=l)=(1-u)u^l.
\]
A skeleton of \(N\) anchors has \(N+1\) gaps and hence weight \((1-u)^{-2}y^N\), where \(y=u/(1-u)^2\). We retain equal \(A\)-totals and equal \(D\)-totals between the words. Dropping equality for \(B,C\) gives an upper bound and, given the two skeletons, makes the decorations independent.

Let \(F_A\) be the event that both truncated forward scans succeed and \(F_D\) the analogous event for the rotated scans. These events need not be independent. We fix the two skeletons and, at each gap \(g\) between consecutive anchors \(DA\), record whether its two counts vanish. With \([E]\) equal to one if \(E\) is true and zero otherwise, the recorded bits are
\[
 \varepsilon_B(g)=[b_g>0],\qquad \varepsilon_C(g)=[c_g>0].
\]
Denote all these fixed data by \(\xi\). Since a geometric count is positive with probability \(u\), the unnormalized weight of these data, with \(N\) now the total number of anchors in both words, is
\[
 \mu(\xi)=(1-u)^{-4}y^N\prod_{g:\,DA}
 u^{\varepsilon_B(g)+\varepsilon_C(g)}
 (1-u)^{2-\varepsilon_B(g)-\varepsilon_C(g)}.
\]
The product runs over the \(DA\) gaps of both skeletons. Put \(P_A(\xi)=\Pr(F_A\mid\xi)\) and \(P_D(\xi)=\Pr(F_D\mid\xi)\). We retain the bits in \(\xi\) because the weight in Section~\ref{sub:matrix} depends on them.

\begin{lemma}\label{lem:separate}
For each \(\xi\), \(\Pr(F_A\cap F_D\mid\xi)\le P_A(\xi)P_D(\xi)\).
\end{lemma}
\begin{proof}
Vary a single gap count, keeping the others fixed. More partner supply can only help, whereas a new terminal \(C\) resets the reserve to zero and can only hurt. Both claims follow from the monotonicity of \(\delta\).

In a \(DD\)-gap, extra \(B\)'s increase the forward supply without changing an initial run. Rotation takes \(DB^{b_g}C^{c_g}D\) to \(AB^{c_g}C^{b_g}A\), so increasing \(b_g\) may create a terminal \(C\) in the rotated word. The effects are opposite. By rotation the same holds for \(c_g\) in an \(AA\)-gap. A \(B\)-count after \(A\) becomes a \(C\)-count before \(D\). Such a count cannot affect the rotated tests, since it neither ends a body nor changes an initial run there. Similarly a \(C\)-count before \(D\) affects only the rotated tests.

In a \(DA\)-gap the \(B\)-count supplies the forward partner and its presence makes the rotated body end in \(C\). The \(C\)-count plays the opposite role. Given \(\xi\), only the supplies can vary. The initial exterior gap is ignored in the forward direction, the final gap in the rotated direction. A word with no \(A\) has no forward comparisons. Thus a count either affects just one family or acts in opposite directions on the two, with directions independent of the other counts. The counts remain independent given \(\xi\), since each bit conditions just one count. Given positivity, that count is one plus a geometric variable.

Fix all counts except one, \(X\), and view the two success indicators as functions \(f(X),g(X)\). If both depend on \(X\), their monotonicities are opposite. Otherwise one is constant in \(X\). For an independent copy \(X'\), expansion gives
\[
 2\bigl(\mathbb E[fg]-\mathbb E[f]\mathbb E[g]\bigr)
 =\mathbb E\bigl[(f(X)-f(X'))(g(X)-g(X'))\bigr]\le0,
\]
where \(\mathbb E\) denotes expectation. By independence, averaging in this coordinate preserves each remaining pair of opposite monotonicities, or constancy of one factor. Iterating gives the upper bound \(P_A(\xi)P_D(\xi)\).
\end{proof}

\subsection{Two conditional copies and the transfer matrix}\label{sub:matrix}
A direct count would have to follow the two words in both directions at once. We use rotation to replace the rotated tests by a second copy of the forward tests. We can balance the two directions by choosing a weight which is inverted by rotation.

Fix \(q,h,r_1,r_2>0\). In both skeletons together let \(a,d\) count the \(A,D\) anchors and let \(a_2,d_2\) count their respective maximal runs of length at least two. A singleton run has type \(1\), a longer run type \(2\). At a \(DA\)-gap \(g\), let \(i_D(g),i_A(g)\) be the types of the adjacent runs. For example, a gap \(BBC\) between singletons contributes \(r_1/r_1=1\) to the product in
\[
 \omega(\xi)=q^{d-a}h^{d_2-a_2}
 \prod_{g:\,DA}r_{i_D(g)}^{\varepsilon_B(g)}r_{i_A(g)}^{-\varepsilon_C(g)} .
\]
By injectivity and Lemmas~\ref{lem:reserve} and~\ref{lem:separate},
\(T(u^2)\le\sum_\xi\mu(\xi)P_A(\xi)P_D(\xi)\). Indeed, each encoded permutation of length \(n\) contributes \(u^{2n}\), and we still require the two skeletons to have the same number of \(A\)'s and the same number of \(D\)'s.

Reverse both words and exchange \(A,D\) and \(B,C\). This involution on \(\xi\) exchanges \(a,d\), exchanges \(a_2,d_2\), and takes a \(DA\)-gap to a \(DA\)-gap with exchanged run types and presence bits. It preserves \(\mu\), exchanges \(P_A,P_D\), and sends \(\omega\) to \(\omega^{-1}\). First restrict the sum to data with at most a fixed total number of anchors, a finite set invariant under this involution. Apply Cauchy--Schwarz to the factors \(\sqrt{\mu\omega}\,P_A\) and \(\sqrt{\mu/\omega}\,P_D\). Then
\begin{equation}\label{eq:cs}
 \sum_\xi\mu P_AP_D
 \le \biggl(\sum_\xi\mu \omega P_A^2\biggr)^{1/2}\biggl(\sum_\xi\mu \omega^{-1}P_D^2\biggr)^{1/2}
 =\sum_\xi\mu \omega P_A^2 .
\end{equation}
Here the last equality follows by rotation. We can now remove the cutoff by monotone convergence.
Dropping the equality of the \(D\)-totals gives the majorant \(\mathcal M=\sum_\xi\mu\omega P_A^2\) over pairs with equal \(A\)-totals. For a fixed \(\xi\) we decorate each word twice, independently given \(\xi\). Both copies use the same skeletons and the same presence bits. Thus \(P_A^2\) is the probability that the two forward scans succeed in each copy. The factor \(\mu\omega\) occurs only once.

\emph{From runs to segments.}
If a skeleton contains \(n\ge1\) letters \(A\), write it as
\[
 D^l(AD^{g_1-1})\cdots(AD^{g_n-1}),\qquad l\ge0,\quad g_i\ge1 .
\]
Here \(g_i\) counts the anchors in segment \(i\), excluding all gap letters. For \(i<n\) put \(c_i=[g_i=1]\) and set \(c_n=0\). Thus \(c_i\) records whether the \(i\)th \(A\) is followed immediately in the skeleton by another \(A\). If an \(A\)-run starts there, its type is \(1+c_i\), even at the last \(A\). These bits are determined by the skeleton, unlike the two presence bits in a \(DA\)-gap.

Put \(Z=qy\). The \(g\) anchors of a segment contribute \(y^gq^{g-2}=Z^g/q^2\). We assign to each nonempty \(D\)-run its own factor of \(h\), if any, together with the factors of its following \(DA\)-gap and the ensuing \(A\)-run, if present. The prefix carries the initial \(A\)-run factor even when \(l=0\). A terminal segment has no following switch. In this way every run factor occurs once, including those at the boundaries in Lemma~\ref{lem:boundary}.

\emph{The segment weights.}
For successive bits \((c_i,c_{i+1})=(c,k)\) with \(i<n\), let \(W_{c,k}(\tau_1,\tau_2)\) be the total weight of the \(i\)th segment with body categories \(\tau_1,\tau_2\) in the two copies. Sum over anchor counts \(g=g_i\) with \([g=1]=c\), multiplying \(Z^g/q^2\) by the following factors.
\begin{itemize}
\item If \(g=1\), the gap is \(AA\). In each copy the initial and total \(B\)-counts coincide and have the geometric law of Section~2.2. Independently, the ending is \(C\) with probability \(u\) and \(P\) otherwise. The two copies are independent. In particular \(W_{1,k}\) does not depend on \(k\).
\item If \(g\ge2\), the gaps are \(AD\), then \(g-2\) gaps \(DD\), then \(DA\). The first \(g-1\) \(B\)-counts in each copy are independent geometric variables, the first being the initial request. The final \(DA\)-gap has two shared bits. The masses for \(\varepsilon_B=0,1\) are \(1-u,ur_{1+[g\ge3]}\), respectively. When \(\varepsilon_B=1\), each copy adds one plus its own geometric count to the total. Independently, \(\varepsilon_C=0,1\) have masses \(1-u,u/r_{1+k}\) and give endings \(I,C\), respectively. Multiply by \(h^{[g\ge3]-k}\) for the \(D\)-run and the following \(A\)-run.
\end{itemize}
Each shared bit carries its mass once. For instance, if \(g=2\), \(\varepsilon_B=1\) and all geometric counts vanish, both copies have \((\ell,m)=(0,1)\). We cap the counts after addition. All unused counts, including internal \(C\)-counts, sum out to one.

\emph{Reading the partners in opposite orders.}
The endings \(I,C\) each allow \(28\) pairs \(0\le\ell\le m\le6\), and \(P\) allows the seven with \(\ell=m\), giving \(63\) categories. For categories \(\tau,\sigma\) of two partners in one copy, suppose the first scan goes from \(i\) to \(i'\) and the second from \(j\) to \(j'\), each in its own order. When we follow the first word, we traverse the second transition backwards. For nonrejecting states put \(E_{\alpha,\beta}(\tau,\sigma)=1\) if
\[
 \delta(i,\tau,\sigma)=i',\qquad\delta(j,\sigma,\tau)=j',
 \qquad \alpha=(i,j'),\quad\beta=(i',j),
\]
and put it equal to zero otherwise. For example, pure bodies with counts \(2,3\) take \(i=j=1\) to \(i'=2,j'=0\), so the edge goes from \((1,0)\) to \((2,1)\).

The same reversal applies to the bits. If the successive bits are \(c,k\) in the first word and \(c',k'\) in the second, each in its own order, the edge goes from \((c,k')\) to \((k,c')\). The bits are common to the two copies, whereas each copy has its own pair of states. We therefore obtain the transfer matrix
\begin{equation}\label{eq:matrix}
\begin{aligned}
 K_{((c,k'),\alpha_1,\alpha_2),((k,c'),\beta_1,\beta_2)}
 =\sum_{\tau_1,\tau_2,\sigma_1,\sigma_2}
 W_{c,k}(\tau_1,\tau_2)W_{c',k'}(\sigma_1,\sigma_2)
 \prod_{\nu=1}^2 E_{\alpha_\nu,\beta_\nu}(\tau_\nu,\sigma_\nu).
\end{aligned}
\end{equation}
There are \(4\cdot5^4=2500\) indices. At the next pair the first scan starts at \(i'\), while the second must finish at \(j\). Thus multiplication matches the two scans at their common boundary in each copy and also matches the bits that determine the run weights. Summing over the intermediate indices counts exactly the compatible paths.

\begin{lemma}\label{lem:boundary}
Let \(\mathbf1\) be the column vector of \(2500\) ones. If \(Z<1\), there are finite constants \(b_0,b_1\), given below, such that
\[
 \mathcal M\le b_0+b_1\sum_{j\ge1}\mathbf1^{\mathsf T}K^j\mathbf1.
\]
\end{lemma}
\begin{proof}
Let \(N_A\) be the common number of \(A\)'s. For \(N_A\ge3\), omit the first and last pairs of comparisons. This removes the first and last segments of each word, leaving \(j=N_A-2\) pairs with their original bits. Every accepted decoration gives a path through these pairs by restricting its four scans. Summing over all boundary states and bits can only enlarge the sum. By \eqref{eq:matrix} the interior contribution is therefore bounded by \(\mathbf1^{\mathsf T}K^j\mathbf1\). We sum over the two prefixes and the omitted segments without imposing comparisons.

At a \(DA\)-gap with run types \(d,1+c\), the sum over the two presence bits is \(f_{d,c}=(1-u+ur_d)(1-u+u/r_{1+c})\). A \(D\)-only word has prefix mass \(P_*=1+Z+hZ^2/(1-Z)\). If a prefix precedes an \(A\)-segment with bit \(c\), its mass is
\[
 P_c=h^{-c}\bigl(1+Zf_{1,c}+hZ^2 f_{2,c}/(1-Z)\bigr).
\]
The three terms correspond to prefix lengths zero, one and at least two. The terminal segment has mass \(Q_*=q^{-2}(Z+Z^2+hZ^3/(1-Z))\), from lengths one, two and at least three. Likewise, summing the category masses \(W_{c,k}\) gives
\[
 S_{1,k}=q^{-2}Z,\qquad S_{0,k}=q^{-2}h^{-k}\bigl(Z^2f_{1,k}+hZ^3 f_{2,k}/(1-Z)\bigr).
\]
Put \(F_k=\sum_{c=0}^1P_c S_{c,k}\), \(F_*=\max(F_0,F_1)\). Given the next bit \(k\), the prefix and first segment have mass \(F_k\). The assigned weights include the switches and the discarded counts are conditionally independent of the interior. Thus the boundary factors of the two words contribute at most \((F_*Q_*)^2\) per interior path. For zero, one or two pairs the unrestricted mass before gap normalization is \(P_*^2,(P_0Q_*)^2,(F_0Q_*)^2\), respectively, since the terminal bit is zero even for a lone \(A\)-segment. Restoring the normalization gives
\begin{align*}
 b_0&=(1-u)^{-4}\bigl(P_*^2+(P_0Q_*)^2+(F_0Q_*)^2\bigr),\\
 b_1&=(1-u)^{-4}(F_*Q_*)^2.
\end{align*}
\end{proof}

\begin{proof}[Proof of Theorem~\ref{th:growth}]
\emph{Exact matrix bound.} Use \(u=u_0\) and
\[
 q=877/1000,\qquad h=131/125,\qquad r_1=92/125,\qquad r_2=13/20 .
\]
Here \(Z=244526017000/520099150041<1\). Evaluate \(W\) through \(g=60\) by rational arithmetic. Beyond \(60\) the endings must coincide and must be \(I\) or \(C\). Adding the entire remaining mass
\[
 q^{-2} h^{1-k}(1-u+ur_2)(1-u+u/r_{1+k})\,Z^{61}/(1-Z)
\]
to every such entry of \(W_{0,k}\) bounds it from above. Round each upper entry upward to a multiple of \(10^{-9}\). The nonnegative sum in \eqref{eq:matrix} then gives \(K\le 10^{-18}G\) entrywise for an integer matrix \(G\).

The file \path{matrix/global_witness2500.json} in \path{Numerical_Certificate.zip} supplies a positive integer vector \(V\). With \(\theta=\max_i (GV)_i/(10^{18}V_i)\), the \(2500\) integer comparisons give
\[
  1-\theta=\min_i\frac{10^{18}V_i-(GV)_i}{10^{18}V_i}>3.53\cdot10^{-6}.
\]
Appendix~\ref{app:matrix} gives the ordering and verification procedure, and Table~\ref{tab:mass} gives the four table sums. Thus \(KV\le\theta V\) and, by nonnegativity, \(K^jV\le\theta^jV\). Since \(\mathbf1\le V/\min_i V_i\), summing the geometric bound and using \eqref{eq:cs} and Lemmas~\ref{lem:separate} and \ref{lem:boundary} gives
\[
 T(u_0^2)\le\sum_\xi\mu P_AP_D\le\sum_\xi\mu\omega P_A^2\le\mathcal M
 \le b_0+b_1\frac{\sum_i V_i}{(\min_i V_i)(1-\theta)}<\infty .
\]
The first two sums retain equality of the \(A\)-totals and of the \(D\)-totals between words.

\emph{Passage to the growth rate.} No \(1324\) crosses a skew cut, so \(a_{m+n}\ge a_ma_n\). For fixed \(m\ge1\), write \(n=jm+r\), \(0\le r<m\). Then \(a_n\ge a_m^j\), so \(\liminf a_n^{1/n}\ge a_m^{1/m}\). Taking the supremum over \(m\) proves existence of the limit, finite since \(a_n\le16^n\) by injectivity. Taking \(n\)-th roots in \(a_nu_0^{2n}\le T(u_0^2)\) gives \(L_{1324}\le u_0^{-2}\).
\end{proof}

\subsection{The value at the radius of convergence}\label{sub:critical}

We next bound \(T\) at its radius of convergence. B\'ona \cite{BonaNR} assigns a greedy staircase gridding to each avoider. We count all griddings satisfying a weaker condition that still allows us to recover the cuts.

\begin{proposition}\label{prop:critical}
Let \(R\) be the radius of \(T\), and let \(C\) be the Catalan series. Then
\[
 T(R)\le \frac32-R\bigl(C(R)-1\bigr)^2<1.49933 .
\]
\end{proposition}

\begin{proof}
\emph{Counting griddings.} In the descending staircase of \cite{bbep}, the first cell is at the top left. Each step is one cell down from an odd cell or one cell to the right from an even cell. Read a column from left to right and a row from top to bottom. We call a gridding of a nonempty \(1324\)-avoider \emph{admissible} if its occupied cells are \(1,\ldots,k\) for some \(k\), the odd cells avoid \(213\), the even cells avoid \(132\), and the reading of each pair \(i,i+1\) begins in cell \(i\). Only the assignment of points to cells is counted.

Let \(\mathcal G_N(t)\) count admissible griddings of permutations of length at most \(N\). We use B\'ona's two-list construction \cite[\S3]{BonaNR}. We give the avoidance and recovery arguments of \cite[Lemmas~4.1 and~3.2]{BonaNR} for admissible inputs, since here we must recover the cell assignments as well as the permutations. Take two lists of \(m\) admissibly gridded permutations of length at most \(N\) and pad each staircase at the end with empty cells to give \(N\) cells. Within each list concatenate corresponding column readings in list order and do the same for the rows. These two rules assign positions and values. Each cell is a skew sum of the corresponding parts, and hence retains its triple avoidance.

Rotate the second staircase through \(180^\circ\) and put it to the left of the first, with its bottom row level with the top row of the first. Rotation preserves \(1324\) and interchanges the two triple restrictions. Write \(P_j\) for the first cell of member \(j\) of the first list and \(Q_j\) for the rotated first cell of member \(j\) of the second list. Read the common row from top to bottom in whole blocks
\[
 Q_m,P_1,Q_{m-1},P_2,\ldots,Q_1,P_m .
\]
This preserves both orders within the row. Each input retains its pattern up to the indicated rotation.

The endpoints of a \(1324\) would share a column or a row, since cells two or more steps apart are in skew order. All four points would then lie in that strip. Three or more points in the top cell of a column or the right cell of a row would contain \(213\), and three or more in the other cell would contain \(132\). Thus each cell supplies an increasing pair. In a column the four points read lower, upper, lower, upper, and in a row they read right, left, right, left. Each pair lies in a single input by skew order. Away from the common row different inputs occupy disjoint intervals of the reading, so alternation would put all four points in one input. In the common row each pair lies in one block. Both cases are impossible.

Given the output permutation and the \(2N\) cell sizes, summing the sizes determines all row and column boundaries. The common row has exactly \(2m\) runs of left and right points. Their lengths give all the first-cell sizes. Undo the rotation on the left. Suppose we know the sizes at cell \(i\) in one list. Skip zero sizes, since all later cells of those inputs are empty. For each positive size count that many letters \(i\) in the reading of \(i,i+1\), then cut just before the next \(i\), or at the end. The first-letter condition forces these cuts. They give the next sizes and identify the actual points of each input. We therefore recover the two lists with all their cell assignments.

For an output of length \(n\), each of the \(2N\) sizes lies between zero and \(n\), and the common row determines \(m\). Hence for \(0<t<R\),
\[
 \sum_{m\ge1}\mathcal G_N(t)^{2m}\le\sum_{n\ge1}(n+1)^{2N}a_nt^n<\infty .
\]
Hence \(\mathcal G_N(t)<1\). Letting \(t\uparrow R\) for fixed \(N\), then \(N\to\infty\), gives \(\mathcal G(R)\le1\), where \(\mathcal G\) counts all admissible griddings.

\emph{Recovering the cuts.} Call a join between consecutive cells \emph{separated} if all points of the earlier cell precede and exceed all points of the later one. Cut at every separated join. Each cut is a skew cut of the whole permutation, since nonadjacent cells are already in skew order. Let \(\mathcal H\) count admissible griddings with no separated join. A piece starting at an even cell is put in standard orientation by reflection in the descending diagonal, sending \((i,j)\) to \((n+1-j,n+1-i)\) in a piece of size \(n\). This exchanges the readings and the triple restrictions, preserving separation and \(1324\)-avoidance.

Conversely, take a sequence of such pieces and form their skew sum, reflecting a piece precisely when its first cell will have even index. Each new join is separated and satisfies the first-letter condition. Cutting there recovers precisely the chosen pieces, even if a piece admits further skew cuts within its cells. Splitting off the first piece gives
\[
 \mathcal G=\mathcal H+\mathcal H\mathcal G,\qquad
 \mathcal H(R)=\frac{\mathcal G(R)}{1+\mathcal G(R)}\le\frac12 .
\]

The greedy staircase \cite[\S2]{BonaNR} gives one gridding counted by \(\mathcal H\) for every nonempty avoider. Indeed, take alternately the longest top slice avoiding \(213\) and the longest left slice avoiding \(132\). The first-letter property is Lemma~2.1 of \cite{BonaNR}. After a top slice the highest excluded point, if any, is the minimum of a \(213\) with two points of that slice. It belongs to the next cell by the first-letter property at the next step, or because that cell finishes the plot. A point of the old cell lies to its right, so the join is not separated. Reflection gives the other case.

Every \(213\)-avoider with its minimum strictly between the two ends gives a second choice. Put the minimum alone in cell 2 and all other points in cell 1. The first point gives the required initial letter and the last prevents separation. The greedy gridding uses only one cell. For example, \(312\) has the two cell words \(111\) and \(121\) in position order. This example also explains why we retain the cell sizes in the two-list construction. With \(312\) as the sole member of the first list and \(1\) as the sole member of the second, both choices give \(4312\), with different cell sizes.

By reverse complementation the \(213\)-avoiders have series \(C\). Those beginning with their minimum and those ending with it each have series \(tC\), since an end minimum cannot participate in a \(213\). Only the permutation \(1\) belongs to both sets. Hence the extra choices have series
\[
 E(t)=C-1-2tC+t=t(C-1)^2.
\]
Since \(132\)-avoiders avoid \(1324\), \(R\le1/4\) and \(C(R)\) is finite. We have \(T(R)-1+E(R)\le\mathcal H(R)\), as required.

Finally \(s_0=77741150041/10^{12}\le R\) by Theorem~\ref{th:growth}. Taking the terms of \(E\) through degree nine gives
\[
 E(R)\ge s_0^3(1+4s_0+14s_0^2+48s_0^3+165s_0^4+572s_0^5+2002s_0^6)
 >\frac{6701}{10^7}.
\]
This proves the strict bound. Appendix~\ref{app:stairs} gives the first counts in Table~\ref{tab:stairs}.
\end{proof}

Let \(T_{\rm ind}(t)\) count nonempty skew-indecomposable \(1324\)-avoiders. Since a skew sum of avoiders again avoids \(1324\), unique factorization gives \(T=1/(1-T_{\rm ind})\). Thus Proposition~\ref{prop:critical} yields
\[
 T_{\rm ind}(R)=1-1/T(R)<0.33304,
\]
improving the bound \(1/2\) in \cite[Remark~4.2]{BonaNR}.

\Needspace{16\baselineskip}
\section{Enumeration by right-to-left maxima}\label{sec:records}

The entries southwest of a right maximum form a \(132\)-avoider. As we pass from one maximum to the next, some of these entries disappear and others remain. Recording exactly which entries survive will allow us to reconstruct the permutation.

\subsection{Record windows}\label{sub:windows}
Let \(A_k(t)\) count \(1324\)-avoiders with exactly \(k\) right maxima, by length. Only the empty permutation contributes to \(A_0=1\). With a single right maximum, the last entry is the largest and follows an arbitrary \(132\)-avoider, so \(A_1=tC\).

\begin{theorem}\label{th:fixed}
For every fixed nonnegative integer \(k\),
\[
 A_k(t)\in\mathbb Q(t,C(t)).
\]
In particular \(A_k\) is algebraic of degree at most two over \(\mathbb Q(t)\). The proof gives an algorithm for computing such an expression for any given \(k\).
\end{theorem}

Write a nonempty permutation as \(B_1M_1\cdots B_kM_k\), where \(M_1>\cdots>M_k\) are its right maxima. Call the entries of the possibly empty blocks \(B_i\) \emph{ordinary}. They may be left minima. Each entry of \(B_i\) lies below \(M_i\), the maximum of the suffix starting with \(B_i\). The \emph{window} \(W_i\) is the standardized word southwest of \(M_i\). For a word \(w\) of distinct entries and \(0\le j\le |w|\), let \(\operatorname{pre}_j w\) and \(\operatorname{low}_j w\) be the standardized restrictions to the first \(j\) positions and the smallest \(j\) values, respectively. Thus \(\operatorname{pre}_2(231)=12\), whereas \(\operatorname{low}_2(231)=21\). Both restrictions are empty for \(j=0\).

We call a sequence of windows in \(\Av(132)\), together with the deletion sizes in the next lemma, a \emph{history}. The survivors of each deletion form a restriction by value in one window and a prefix in the next.

\begin{lemma}\label{lem:windows}
Avoiders with \(k\ge1\) right maxima correspond bijectively to sequences of \(132\)-avoiders \(W_1,\ldots,W_k\) and integers \(h_1,\ldots,h_{k-1}\) satisfying, for \(i<k\),
\[
 0\le h_i\le |W_i|,\qquad
 j_i=|W_i|-h_i\le |W_{i+1}|,\qquad
 \operatorname{low}_{j_i}W_i=\operatorname{pre}_{j_i}W_{i+1}.
\]
Their length is \(k+|W_k|+\sum_{i<k}h_i\).
\end{lemma}
\begin{proof}
\emph{Forward map.} A \(132\) in \(W_i\) extends to \(1324\) at \(M_i\). Conversely, in any occurrence of \(1324\) replace the fourth point by the largest point in the suffix starting there. This gives a \(132\) in a record window. Between consecutive windows the points lost are precisely the \(h_i\) largest, those above \(M_{i+1}\). The new points appear at the right as \(B_{i+1}\). This gives the displayed conditions.

\emph{Inverse map.} Label the entries of \(W_1\) in position order. Carry the surviving labels into the prefix of the next window in that order, and give fresh labels to its remaining positions. The rank condition preserves all comparisons between survivors. Place the labels in their block positions, separated by the \(k\) record positions. To assign the values \(1,2,\ldots\), first take \(W_k\) in increasing value order, then \(M_k\), then the entries deleted at step \(k-1\) in their former value order, then \(M_{k-1}\), and continue backwards. Each deleted group lies strictly between the adjacent record values. All points to the right of \(M_i\) lie below the group deleted at step \(i\). This specifies every comparison, even if a group or a block is empty. The inserted records exceed their suffixes, and each ordinary point has its block record above and to its right. The recovered windows are the prescribed \(132\)-avoiders, so the permutation avoids \(1324\). Each ordinary point is either deleted once or belongs to \(W_k\), which gives the length formula.
\end{proof}

For windows \(21,1\) with \(h_1=1\), label the first window \(a,b\). Only \(b\) survives and the second block is empty. The position order is \(a,b,M_1,M_2\) and the value order is \(b<M_2<a<M_1\), recovering \(3142\). For \(2413\), windows \(1,21\) retain value \(2\) and append \(1\).

\subsection{Two maxima and the recursion for more maxima}\label{sub:twomaxima}

For two maxima there is one overlap. To count its extensions we use skew components. A nonempty \(132\)-avoider splits as \(l\,\max\,r\), with every left entry above every right entry. It is skew-indecomposable exactly when \(r\) is empty, since a word ending in its maximum has no skew cut. Let \(d(s)\) count the skew components of \(s\), with \(d(\varnothing)=0\). Write \(s_{i:j}\) for the standardized concatenation of components \(i\) through \(j\).

Let a \emph{high extension} of \(s\in\Av(132)\) be a \(132\)-avoider whose \(|s|\) smallest entries form \(s\). Thus the additional entries have larger values but may occur anywhere. For instance, the one-entry high extensions of \(21\) are \(321,231,213\). Let \(E(s)\) be the generating function of all high extensions of \(s\), counting only additional entries. In particular \(E(\varnothing)=C\), where \(C=C(t)\).

If \(s\) is the overlap, the first window extends \(s\) and the second begins with a prefix of pattern \(s\). Since \((\operatorname{pre}_i w)^{-1}=\operatorname{low}_i(w^{-1})\), the inverse second window extends \(s^{-1}\). Lemma~\ref{lem:windows} joins these independent choices uniquely. Counting the overlap once and summing over \(s\in\Av(132)\) gives
\[
 A_2(t)=t^2\sum_s t^{|s|} E(s)E(s^{-1}).
\]

To evaluate \(E(s)\), split a nontrivial high extension at its largest entry. If all old entries lie to the right, the left part is unrestricted, contributing \(tCE(s)\). If all lie to the left, the right part must be empty, contributing \(tE(s)\). Otherwise the old entries on the left form an initial sequence of \(i\) full skew components, and all entries on the right are old. The contribution for this split is \(tE(s_{1:i})\), with the old suffix prescribed. The trivial extension contributes one. Consequently, for nonempty \(s\) with \(d=d(s)\),
\[
 (1-tC-t)E(s)=1+t\sum_{i=1}^{d-1}E(s_{1:i}).
\]
By induction the result depends only on \(d\). Writing it as \(E_d\), we have \(E_0=C\), \(E_1=C^2\) from \(1-tC-t=C^{-2}\), and subtracting the recurrence at successive positive \(d\) gives \(E_{d+1}=CE_d\). Hence \(E_d=C^{d+1}\). Inversion reverses component order and preserves their number. Each skew component has series \(tC\), so
\begin{align*}
 A_2&=t^2\sum_{d\ge0}(tC)^d C^{2d+2}
     =\frac{t^2 C^2}{1-tC^3}
     =\frac{t^2 C}{1-tC(1+C)}\\
    &=t^2+3t^3+11t^4+43t^5+\cdots .
\end{align*}
The third equality uses \(C=1+tC^2\). Callan and Mansour \cite[\S2.5, p.~339]{CM} obtain \(F_{\rm indec}(t)=1/(1-t/\sqrt{1-4t})\) for permutations indecomposable under the direct sum and avoiding \(3214,3241,4213\), with constant term one. Substituting \(\sqrt{1-4t}=1-2tC\) in our formula gives \(A_2=t^2/(\sqrt{1-4t}-t)=t(F_{\rm indec}-1)\).

For \(i\ge1\), let \(F_i(w)\) count histories of \(i\) windows ending at \(w\in\Av(132)\), with \(t\) marking deleted points. Then \(F_1(w)=1\). Choose the surviving prefix of \(w\), then its high extension \(v\) that was the preceding window. By Lemma~\ref{lem:windows},
\[
 F_{i+1}(w)=\sum_{j=0}^{|w|}\ \sum_{h\ge0} t^h
 \sum_{\substack{|v|=j+h,\; v\in\Av(132)\\\operatorname{low}_j v=\operatorname{pre}_j w}} F_i(v),
 \qquad A_k(t)=t^k\sum_{w\in\Av(132)} t^{|w|}F_k(w)\quad(k\ge1).
\]
Here \(t^h\) counts deleted entries, \(t^k\) the maxima, and \(t^{|w|}\) the surviving ordinary points. Since \(F_1=1\), we have \(F_2(w)=\sum_{j=0}^{|w|}E(\operatorname{pre}_j w)\). Although \(123\) and \(213\) each have one skew component, their prefixes of length two have one and two components, respectively. The four prefixes therefore give
\[
 F_2(123)=C+3C^2,\qquad F_2(213)=C+2C^2+C^3.
\]
Thus the length and component count alone do not determine the next history sum.

Section~\ref{sub:finite} gives an algorithm for computing \(A_k\) for any fixed \(k\). For \(k=3\) we can split the history at the middle window, and for \(k=4\) at the overlap of the two middle windows. Put \(z=C(t)-1\) and
\[
 D_1=1-z-z^2,\quad D_2=1-z-2z^2+z^4,\quad
 D_3=1-z-3z^2+3z^4+z^5.
\]
The two evaluations give
\[
 A_3(t)=\frac{(tC)^3P_3(z)}{D_1^3D_2},\qquad
 A_4(t)=\frac{(tC)^4P_4(z)}{D_1^5D_2^5D_3},
\]
where \(P_3(z)=1-z+2z^3-z^4-2z^5+z^6+z^7\) and \(P_4(z)=\sum_{j=0}^{31}p_jz^j\) is given in Table~\ref{tab:p} in Appendix~\ref{app:fractions}.
In particular, \(A_3=t^3+6t^4+35t^5+197t^6+\cdots\) and
\(A_4=t^4+10t^5+85t^6+651t^7+\cdots\). Appendix~\ref{app:formulas} proves both formulas without using Theorem~\ref{th:fixed}. Writing each skew component as an interior \(l_i\) followed by its maximum, we express each one-sided sum as an affine function of the prefix sums \(F(l_i)\) defined in Appendix~\ref{app:growing}. Pairing the word with its inverse then gives a closed expression. Both expansions agree with enumeration by insertion through length \(25\) (Table~\ref{tab:layers}).

\subsection{Finite recursions for the window sums}\label{sub:finite}
To pass from \(F_i\) to \(F_{i+1}\) we sum first over high extensions and then over prefixes. Even for fixed \(k\) there are infinitely many possible windows. We shall encode their contributions by finitely many auxiliary functions. The point is to choose them so that, after summing over all windows, we can solve for them a block at a time by linear equations.

Split a nonempty \(132\)-avoider at its maximum as \(l\,\max\,r\), standardizing both parts. Iterating on the right lists the skew components \(l_1\max,\ldots,l_d\max\), each ending in its own maximum. For example, \(d(s)=1+d(r)\) gives \(E(s)=CE(r)\). Hence \(S=\sum_{s\in\Av(132)}t^{|s|}E(s)\) satisfies \(S=C+tC^2S\), since the left part is arbitrary. This is the simplest instance of the linear equations used below.

Over a field \(F\) of characteristic zero, fix a vector \(e\in F^m\) and a bilinear map \(B:F^m\times F^m\to F^m\). An \emph{evaluation} assigns a vector to each \(s\in\Av(132)\) by the rule
\[
 V(\varnothing)=e,\qquad V(l\,\max\,r)=B(V(l),V(r)).
\]
A linear functional of \(V(s)\) gives a scalar statistic. We say the evaluation is \emph{ordered in blocks} if the first block consists of the constant coordinate \(1\) and each later block has the following property. In its split rule each product uses only earlier or current coordinates, with at most one factor from the current block. Thus coordinates in a block may be coupled. For instance, \((1,E)\) has two blocks, since the second coordinate at a split is \(1\cdot CE(r)\). We also use the same definition over the ring \(\mathcal R=\mathbb Q(t,C(t))\cap\mathbb Q[[t]]\), replacing \(F^m\) by \(\mathcal R^m\).

\Needspace{11\baselineskip}
\begin{lemma}\label{lem:blocks}
Let \(V\) be an evaluation ordered in blocks. Then \(\sum_{s\in\Av(132)}x^{|s|}V(s)\) has entries in \(F(x,C(x))\). Moreover, the high-extension and prefix sums
\[
 E_x(s)=\sum_{h\ge0}x^h\!
    \sum_{\substack{|w|=|s|+h\\ \operatorname{low}_{|s|}w=s}}V(w),
 \qquad
 U(s)=\sum_{j=0}^{|s|}V(\operatorname{pre}_j s),
\]
with \(w\in\Av(132)\), are linear outputs of evaluations ordered in blocks, over \(F(x,C(x))\) for \(E_x\) and over \(F\) for \(U\). If the original evaluation is over \(\mathcal R\) and \(x=t\), the total and both new evaluations are defined over \(\mathcal R\).
\end{lemma}
\begin{proof}
\emph{Summing over all words.} The first block sums to \(C(x)\). Suppose we know the totals for all earlier blocks. The left and right subtrees vary independently, so the sum of each product in the next block is a product of totals. At most one factor is still unknown. Including the empty tree and giving the root weight \(x\), we obtain a system \(Y=b+xNY\) for the vector \(Y\) of current totals. Both \(b\) and \(N\) have entries in \(F(x,C(x))\) regular at zero. Since \(I-xN\) has constant term \(I\), the solution \(Y=(I-xN)^{-1}b\) belongs to the same field. This proves the first assertion by induction. The full vector \(A=E_x(\varnothing)\) satisfies \(A=e+xB(A,A)\).

\emph{High extensions.} For a nonempty \(s\) with skew components \(l_1\max,\ldots,l_d\max\), let
\[
 M_i=B(V(l_i),\cdot),\qquad K_x=I-xB(A,\cdot)-xB(\cdot,e).
\]
The product \(M_1\cdots M_d\) evaluates the components from right to left, starting with \(e\), so \(V(s)=M_1\cdots M_d e\). For \(s\ne\varnothing\) we claim that
\begin{equation}\label{eq:extension}
 K_x E_x(s)=V(s)+x\sum_{i=1}^{d-1}
 B\big(E_x(s_{1:i}),M_{i+1}\cdots M_d e\big).
\end{equation}
The extension with no new point contributes \(V(s)\). Otherwise split at the new maximum. If all old entries are on the right, the left subtree is arbitrary, giving \(xB(A,E_x(s))\). Once an old entry lies on the left, every entry on the right is smaller, hence old. If the right part is empty we obtain \(xB(E_x(s),e)\). Otherwise the split follows some \(i\) whole components, \(1\le i<d\). The left subtree extends \(s_{1:i}\), and the right subtree is the prescribed suffix with value \(M_{i+1}\cdots M_de\). Moving the two terms containing \(E_x(s)\) to the left gives \eqref{eq:extension}.

The sum in \eqref{eq:extension} has unbounded length. We can nevertheless evaluate it with just two \(m\times m\) matrices. The first evaluates the unextended prefix on any suffix. The second adds the contributions of all possible splits, leaving the suffix as an argument. With \(L_v(w)=B(v,w)\), set
\[
 J_i=M_1\cdots M_i,\qquad
 H_i=\sum_{a=1}^{i} L_{E_x(s_{1:a})}M_{a+1}\cdots M_i,
\]
where an empty product is \(I\). Initially \(J_0=I\) and \(H_0=0\). For example, \(H_2=L_{E_x(s_{1:1})}M_2+L_{E_x(s_{1:2})}\). On appending component \(i+1\), every old suffix gains the factor \(M=M_{i+1}\) on the right. Thus \(H_iMe\) is exactly the sum in \eqref{eq:extension} for \(s_{1:i+1}\). As \(K_x(0)=I\), we may compute
\begin{align*}
 J_{i+1}&=J_iM, & P&=H_iM,\\
 g&=K_x^{-1}(J_{i+1}e+xPe),& H_{i+1}&=P+L_g.
\end{align*}
Indeed \(g=E_x(s_{1:i+1})\), and \(L_g\) accounts for the new split after the last component. This proves the update by induction. To recover the output from \(J_d,H_d\) alone, observe that \(H_de\) includes the extra term \(B(E_x(s),e)\). Adding \(xB(E_x(s),e)\) to both sides of \eqref{eq:extension} gives
\[
 E_x(s)=(I-xB(A,\cdot))^{-1}(J_d+xH_d)e.
\]
For the empty word this reads \((I-xB(A,\cdot))^{-1}e=A\), by the equation for \(A\). Both inverses have constant term \(I\). When \(V\equiv1\), the matrices \(M_i\) equal \(1\) and \(H_i=\sum_{a=1}^i E_a\) with variable \(x\), recovering the scalar recurrence of Section~3.2.

It remains to put the update in the required block form. List the entries of \((J,H)\) in a row of length \(2m^2\). For fixed \(M\) the update is linear in this row. Its matrix \(D(M)\) is itself linear in \(M\), since each term uses \(JM\) or \(HM\) once. Multiplying the initial row on the right by \(Q(s)=D(M_1)\cdots D(M_d)\) applies the updates from left to right, whereas \(M_1\cdots M_d\) acts on the column \(e\) from right to left. The first component ends at the maximum of \(s\), and the others form \(r\). Hence
\[
 Q(\varnothing)=I,\qquad Q(l\,\max\,r)=D\big(B(V(l),\cdot)\big)Q(r).
\]
Each entry on the right is bilinear in the old coordinates of \(l\) and the new coordinates of \(r\). The entries of \(Q\) therefore form a single additional block. Multiplication by the initial row and the formula for \(E_x(s)\) above are both linear in that block.

\emph{Prefixes.} A prefix either lies in \(l\) or contains all of \(l\), the root and a prefix of \(r\). Write \(\widehat V(s)=(V(s),U(s))\), and let \(\lambda\) select the constant first coordinate of \(V\), so \(\lambda(V(r))=1\). Then \(\widehat V(\varnothing)=(e,e)\) and
\[
 \widehat V(l\,\max\,r)=\bigl(B(V(l),V(r)),\ \lambda(V(r))U(l)+B(V(l),U(r))\bigr).
\]
Each new term uses one \(U\)-factor and one earlier factor, so the coordinates of \(U\) form one more block. In either construction we may apply the original linear functional to the output.

\emph{A single variable.} Start over \(\mathcal R\) and use \(x=t\) throughout. In degree \(n\) only words of length at most \(n\), or extensions by at most \(n\) entries, can contribute to the respective infinite sums. Each matrix inverted above has constant term \(I\). Its determinant has reciprocal in \(\mathbb Q(t,C(t))\) regular at zero, hence in \(\mathcal R\). All the constructions therefore stay in \(\mathcal R\).
\end{proof}

\begin{proof}[Proof of Theorem~\ref{th:fixed}]
Start with \(F_1=1\). Given a linear output for \(F_i\), apply the high-extension construction of Lemma~\ref{lem:blocks} with \(x=t\), followed by its prefix construction. The recurrence in Section~3.2 identifies the resulting output with \(F_{i+1}\). After \(k-1\) repetitions the first assertion of the lemma gives \(\sum_w t^{|w|}F_k(w)\in\mathcal R\). Multiplying by \(t^k\) gives \(A_k\) for \(k\ge1\). Since \(A_0=1\) and \(C=1+tC^2\), the degree bound follows. Table~\ref{tab:four} in Appendix~\ref{app:fixedcounts} gives the first coefficients.
\end{proof}

\subsection{A sparse growing number of maxima}\label{sub:sparse}
Give each left minimum weight \(p>0\). Put
\[
 W_{n,k}(p)=\sum_{\substack{\pi\in\Av_n(1324)\\r(\pi)=k}}p^{m(\pi)}.
\]
For instance, the permutations of length three with two right maxima are \(132,231,312\), with respectively one, two and two left minima. Hence \(W_{3,2}(p)=p+2p^2\). A double record such as the final entry of \(231\) contributes its factor \(p\) once.

\begin{theorem}\label{th:sparse}
Fix \(p>0\), and let \(k_n\) be nonnegative integers with \(k_n\to\infty\) and \(k_n/n\to0\). There is a unique \(x_p\in(0,1)\) satisfying
\[
 p=\frac{2(1-x_p)^3}{x_p^2(2-x_p)}.
\]
Then
\[
 \lim_{n\to\infty}W_{n,k_n}(p)^{1/n}
 =\lim_{n\to\infty}\Bigl(\sum_{k=0}^{k_n}W_{n,k}(p)\Bigr)^{1/n}
 =x_p^{-2}.
\]
\end{theorem}

For \(p=1/8,2/3,16/5\) we get \(x_p=2/3,1/2,1/3\) and rates \(9/4,4,9\), respectively.

The proof has two parts. Each right maximum accounts for at most one \(D\) in each word, so there are few interruptions to the stretches free of \(D\)'s. We count these stretches for the upper bound. For the lower bound we join two histories of windows along a common overlap. Both arguments use the series \(q=q_p(t)\), with \(q(0)=0\), defined by
\begin{equation}\label{eq:q}
 q=t\left(p-1+\frac1{1-q}\right).
\end{equation}
Indeed, let \(q\) count skew-indecomposable \(132\)-avoiders by length and left minima. Both statistics add under skew sums, so the series for all \(132\)-avoiders is \(1/(1-q)\). A skew-indecomposable \(132\)-avoider ends in its maximum. This maximum follows an arbitrary \(132\)-avoider and is a left minimum only if it stands alone, giving \eqref{eq:q}. The same series counts primitive Dyck paths (nonempty nonnegative up-down walks from zero to zero with no intermediate return), where \(t\) marks up-steps and \(p\) marks peaks (an up-step followed by a down-step). A Dyck path is a sequence of primitive paths. Enclosing it in an up-step and a down-step creates a peak only if it is empty.

\paragraph{Proof of Theorem~\ref{th:sparse}. The upper bound.}
Between resets the reserve is a running balance of supplies and requests. Give each letter in either word weight \(x\) and each matched \(A\)-pair weight \(p\). Consider an interval of \(h\) consecutive segment pairs with no \(D\) in either body, using the two forward tests with full counts and initially no bound. In positional order let \(a_i,b_i\) be the \(B\)-counts in pair \(i\), and set \(S_0=0\), \(S_i-S_{i-1}=b_i-a_i\). The \(C\)'s in either body form a terminal run. A positive run in the first word at \(i\) is allowed precisely when \(S_i=\min_{i\le j\le h}S_j\). Indeed, after a reset at \(i\), the balance must stay at or above \(S_i\) through the next reset, including the request in that segment, or to the end if there is no further reset. Applying this to every reset gives necessity, and the same balances give sufficiency. The reversed partner scan similarly allows a positive run at \(i\) precisely when \(S_{i-1}=\min_{0\le j\le i-1}S_j\).

Each allowed slot contributes \(v=(1-x)^{-1}=\sum_{l\ge0}x^l\), since it may hold any number \(l\) of \(C\)'s, including zero. For example, take \((a_i,b_i)=(0,1),(2,0),(0,0)\). The heights are \(0,1,-1,-1\). The prefix-minimum departures are at times \(0,2\), and the suffix-minimum arrivals at \(2,3\). The total mass of this decorated walk is \(p^3x^9v^4\). To sum all walks we will cut them at visits to their lowest height, where both kinds of slot can occur.

\begin{lemma}[Interval series]\label{lem:interval}
With \(q=q_p(x^2)\), the series for these intervals, including the empty interval, is
\begin{equation}\label{eq:interval}
 G_p(x)=\frac{1}{1-v^2q}
 \left(1+\frac{v^2(v-1)q}{1-v^2q}\right)^2 .
\end{equation}
\end{lemma}
\begin{proof}
\emph{Returns.} A primitive return starts and ends at the same height and has strictly higher intermediate heights. Replace a pair \((a,b)\) by \(U^{b+1}D^{a+1}\) (up- and down-steps). Valleys occur at the joints, so the replacement is invertible by maximal runs. It takes primitive returns, including a single zero increment, to primitive Dyck paths. A path of semilength \(m\) contributes \(x^{2m}\), with a factor \(p\) for each peak. Hence their series without \(C\)-slots is \(q\).

\emph{Before the first global minimum.} Split at the first and last occurrences of the global minimum. In the initial portion cut at the first subsequent height weakly below the current cut height, until the first global minimum is reached. These pieces are weak descents with intermediate heights strictly above their starting height. The final piece is strict, since this is the first visit to the global minimum. A piece ending \(e\ge0\) below its initial height has last counts \(a=b+r+e\), where \(r\) is the preceding height above the starting level. Replacing \(a\) by \(b+r\) gives a primitive return. Increasing that count by \(e\) is its inverse, with extra weight \(x^e\). Consequently weak and strict descents have series \(vq\) and \((v-1)q\), respectively. Exactly the piece departures are prefix-minimum slots, since all internal heights are higher than the starting height. No arrival before the first global minimum is a suffix minimum. The final arrival is one. Thus each nonfinal piece contributes \(v^2q\), and the final strict piece contributes \(v^2(v-1)q\). Conversely any sequence of weak descents followed by a strict one has its first global minimum at the end, since each piece has strictly higher internal heights. Including the empty choice gives \(1+v^2(v-1)q/(1-v^2q)\).

\emph{Middle and final portions.} Between the two extreme visits to the global minimum there is a sequence of primitive returns. Exactly their departures and arrivals are the prefix- and suffix-minimum slots, one of each per return. Their total series is \((1-v^2q)^{-1}\). Reverse the final portion and exchange \(a,b\). This preserves weights, exchanges the two slot conditions and gives the initial-portion series. At a join the arriving slot belongs to the preceding step, the departing slot to the next step, so no slot is counted twice. These three independently chosen pieces join uniquely at the common minimum, proving \eqref{eq:interval}.
\end{proof}
In our example the first two steps form a strict descent. Removing one \(B\) gives \((0,1),(1,0)\), and the last step is a middle return. See Appendix~\ref{app:sparsechecks} for checks.

The critical denominator of the interval series is \(1-v^2q\). Substituting \(q_p(x^2)=(1-x)^2\) in \eqref{eq:q} gives the equation for \(x_p\), whose right side decreases strictly from infinity to zero by logarithmic differentiation. The quadratic \(q^2-(1+t(p-1))q+tp=0\) has discriminant \((1-t(1+\sqrt p)^2)(1-t(1-\sqrt p)^2)\). Since \(px_p^2/(1-x_p)^2=2(1-x_p)/(2-x_p)<1\), \(x_p^2\) lies below its first branch point \((1+\sqrt p)^{-2}\). The derivative in \(q\) of the right side of \eqref{eq:q} there is \((2-x_p)^{-2}<1\), selecting the smaller root. Hence \(v^2q_p(x^2)\) increases from zero to one at \(x_p\), so \(G_p(x)<\infty\) for \(0<x<x_p\).

\emph{Pairs containing \(D\).}
Allow pairs containing \(D\)'s and drop comparisons across their boundaries. Give each \(D\) an additional weight \(z\in(0,1)\). Put \(y=x/(1-x)^2\). A segment with \(d\) letters \(D\) has unrestricted mass \(y(yz)^d\), since each anchor is followed by an arbitrary gap \(B^i C^j\). Thus pairs with at least one \(D\) have mass
\[
 J=p y^2\big((1-yz)^{-2}-1\big).
\]
For fixed \(0<x<x_p\), choose \(z>0\) small enough that \(yz<1\) and \(JG_p(x)<1\), possible since \(J\to0\). Alternating intervals and exceptional pairs gives the majorant \(M=G_p(x)/(1-JG_p(x))\). Both words of a nonempty image start with \(A\), since the first entry and the entry of value \(1\) are minima. With at most \(k\) right maxima the two words contain at most \(2k\) letters \(D\) altogether. Thus the image has weight at least \(x^{2n}z^{2k}p^{m(\pi)}\), and injectivity gives
\begin{equation}\label{eq:upper}
 \sum_{j=0}^k W_{n,j}(p)\le M x^{-2n} z^{-2k}.
\end{equation}
For \(k=k_n\), the right side of \eqref{eq:upper} has \(n\)-th root \(M^{1/n}x^{-2}z^{-2k_n/n}\to x^{-2}\). Letting \(x\uparrow x_p\) gives \(\limsup_{n\to\infty}\bigl(\sum_{j=0}^{k_n}W_{n,j}(p)\bigr)^{1/n}\le x_p^{-2}\).

\paragraph{Construction for the lower bound in Theorem~\ref{th:sparse}.}
We now construct avoiders from a common overlap and two chains of windows. We first assign weights to the ordinary entries. A point in a window is a left minimum there precisely when it is one in the full permutation, since earlier omitted points exceed the threshold. Taking a prefix or inserting larger values preserves this status for all retained points. Transposition preserves both record types.

Write \(w\supset_h s\) if \(w\) is a \(132\)-avoider obtained by adding \(h\) largest values to \(s\). Fix a common overlap \(s\) immediately after a deletion, before the next block is appended. Call the part of the chain on one side of this overlap an \emph{exterior}. Let \(L_j(s)\) count histories of \(j\) windows with a final deletion to \(s\), excluding the surviving overlap and the \(j\) right maxima from the weight. Each new ordinary point has weight \(t\) and receives \(p\) when it is a left minimum. More precisely, put \(c(w,s)=t^h p^{m(w)-m(s)}\) for \(w\supset_h s\). The window bijection gives
\begin{align}
 L_1(s)&=\sum_{h,w\supset_h s}c(w,s),\notag\\
 L_{j+1}(s)&=\sum_{h,w\supset_h s}c(w,s)
             \sum_{i=0}^{|w|} L_j(\operatorname{pre}_i w). \label{eq:exterior}
\end{align}
Here \(w\) is the last window and its chosen prefix is the preceding overlap. The factor \(c(w,s)\) counts \(w\) outside \(s\), while \(L_j\) counts earlier points outside the prefix. Write \(F\succeq G\) if \(F-G\) has nonnegative coefficients. The empty addition gives \(L_1(s)\succeq1\).

For \(2j\) maxima split between windows \(j,j+1\). If \(c_i\) is the position of \(M_i\), the overlap occupies \(X<c_j,\ Y<M_{j+1}\) in position and value coordinates. For \(3142\) it consists of the entry \(1\). Transposition takes this rectangle to \(X<M_{j+1},\ Y<c_j\) with pattern \(s^{-1}\). It reverses the maxima, sending \(W_i\) to \(W'_{2j+1-i}=W_i^{-1}\). Since \((\operatorname{pre}_\ell w)^{-1}=\operatorname{low}_\ell(w^{-1})\), every right-chain transition becomes a left-chain transition in reverse order. Choose histories counted by \(L_j(s)\) and \(L_j(s^{-1})\) independently, transpose and reverse the second, and identify the two final overlaps. Lemma~\ref{lem:windows} fixes all ranks. Count the overlap once and give each right maximum the lower weight \(a=\min(1,p)\).

A lower bound per skew component on either side now yields a geometric series.
\begin{lemma}\label{lem:witness}
Define \(u_1(t)=1\) and \(u_{j+1}(t)=1+t/(1-t-q_p(t)u_j(t))\). Then for \(j\ge1\),
\[
 \sum_{n\ge0}W_{n,2j}(p)t^n
 \succeq H_j(t):=\frac{a^{2j} t^{2j}}{1-q_p(t)u_j(t)^2}.
\]
\end{lemma}
\begin{proof}
We prove \(L_j(s)\succeq u_j^{d(s)}\) for all \(s\). For the induction step put \(u=u_j\) and \(P_w=\sum_{i=0}^{|w|}u^{d(\operatorname{pre}_i w)}\). Splitting at the maximum gives \(P_{l\,\max\,r}=P_l+uP_r\), since the prefix containing the root begins with one complete skew component. Write \(G_s=\sum_{h,w\supset_h s}c(w,s)P_w\), a lower bound for \(L_{j+1}(s)\).

Suppose \(s\) has \(d\ge1\) components. The term with no new point is at least one. Split each nontrivial extension at its largest new point. If no old point is to its left, keep the \(uP_r\) term. The new left subtree and root give one arbitrary skew-indecomposable word of weight \(q_p(t)\) above all the old points. If all old points are on the left, the right part is empty. Keep \(P_l\), with multiplier \(t\) for a root above an old point. Finally, if the split follows \(i\) old components with \(0<i<d\), the right suffix is unchanged. Keeping \(P_l\) gives \(tG_{s_{1:i}}\). The suffix maintains its old left minima because every point of the left part is higher. The root cases are disjoint, so retaining these terms gives
\[
 G_s\succeq 1+(t+qu)G_s+t\sum_{i=1}^{d-1}G_{s_{1:i}},\qquad q=q_p(t).
\]
Let \(\Delta=1-t-qu\). Since \(t+qu\) has zero constant term, geometric iteration gives \(G_s\succeq \Delta^{-1}(1+t\sum_{i=1}^{d-1}G_{s_{1:i}})\). Induct on \(d\), substituting \(\Delta^{-1}(1+t/\Delta)^{i-1}\) for each earlier lower bound and summing the finite geometric sum to obtain
\[
 G_s\succeq (1+t/\Delta)^{d-1}/\Delta \succeq (1+t/\Delta)^d .
\]
The first expression divided by the second is \(1/(1-qu)\), which has constant term one and nonnegative coefficients. For the empty overlap it suffices to keep the empty choice. This completes the induction.

Inversion preserves the number of skew components. An overlap of \(d\) components has series \(q^d\) with the original minimum weights, and the two independent exterior choices contribute at least \(u_j^{2d}\). Summing the central overlap gives \(\sum_{d\ge0}q^d u_j^{2d}\). Restoring the \(2j\) right maxima and their lower weight \(a^{2j}\) proves the result.
\end{proof}

\begin{proof}[Completion of the proof of Theorem~\ref{th:sparse}]
Put \(t_*=x_p^2\) and write \(q=q_p\). At \(t_*\) we have \(\sqrt{q(t_*)}=1-x_p\). Thus \(1/\sqrt{q(t_*)}\) is a fixed point of the iteration for \(u_j\), since \(1-t_*-\sqrt{q(t_*)}=x_p(1-x_p)\). We show that just above \(t_*\) the iterates cross \(1/\sqrt q\), giving a pole of \(H_j\) near \(t_*\).

\emph{Locating the pole.} Choose \(t>t_*\) sufficiently close to \(t_*\) to stay below the branch point of \(q\). While \(1\le u\le1/\sqrt{q(t)}\), the denominator \(1-t-q(t)u\) is positive, since its lower bound \(1-t-\sqrt{q(t)}\) equals \(x_p(1-x_p)>0\) at \(t_*\). At this fixed \(t\) the iteration defining \(u_j\) is increasing until it crosses \(1/\sqrt q\). Indeed its map is increasing and its value at 1 exceeds 1. If there were no crossing, the iterates would converge to a real fixed point. Its equation and discriminant are
\[
 qu^2-(1-t+q)u+1=0,\qquad
 \big((1-\sqrt q)^2-t\big)\big((1+\sqrt q)^2-t\big).
\]
At \(t_*\) the first factor is zero by the critical equation just obtained. Above \(t_*\), increasing \(q<1\) and \(t\) makes the first factor negative, while the second remains positive. There is no real fixed point, so we may take the least \(j\) with \(q(t)u_j(t)^2\ge1\).

\emph{Coefficients at every large length.} Every earlier denominator stays nonzero on \(|z|\le t\), since
\(\lvert z+q(z)u_i(z)\rvert\le t+q(t)u_i(t)<1\) for \(i<j\), inductively by nonnegativity. All functions used to form \(\kappa_j=q u_j^2\) are analytic on a neighbourhood of that disk. Hence \(\kappa_j(\tau)=1\) at some \(0<\tau\le t\), and \(\kappa'_j(\tau)>0\). Explicitly,
\[
 [z]\kappa_j(z)=p,\qquad [z^2]\kappa_j(z)=
 \begin{cases}p,&j=1,\\3p,&j\ge2.\end{cases}
\]
These follow from \eqref{eq:q} and \(u_j=1+z+O(z^2)\) for \(j\ge2\). On \(|z|=\tau\), equality in \(|\kappa_j(z)|\le \kappa_j(\tau)=1\) requires the terms in degrees one and two to have the same argument, forcing \(z=\tau\). Thus \(H_j\) has a unique dominant pole, which is simple. Subtracting its principal part leaves a function analytic on a larger disk. Consequently
\[
 [z^N]H_j(z)\sim
 \frac{a^{2j}\tau^{2j}}{\tau \kappa'_j(\tau)}\,\tau^{-N}.
\]
By \eqref{eq:upper} with fixed \(k=2j\), the coefficients of \(H_j\) have upper rate at most \(x_p^{-2}\), whence \(\tau\ge t_*\).

\emph{Prescribing the number of maxima.} Keep this \(j\) fixed. For every sufficiently large \(n\), put \(h_n=k_n-2j\ge0\) and \(N=n-h_n\). Append a decreasing skew summand of length \(h_n\) to an avoider of length \(N\) with \(2j\) maxima. The suffix is recoverable by its length, and each of its entries is a new left minimum and right maximum. Skew sums preserve avoidance. Thus
\[
 W_{n,k_n}(p)\ge p^{h_n} W_{N,2j}(p)\ge p^{h_n}[z^N]H_j(z).
\]
Since \(N/n\to1\) and \(p^{h_n/n}\to1\) even for \(0<p<1\), we obtain \(\liminf_{n\to\infty}W_{n,k_n}(p)^{1/n}\ge\tau^{-1}\ge t^{-1}\). Now let \(t\downarrow t_*\). The sum for at most \(k_n\) maxima includes the term for exactly \(k_n\), so the upper bound gives
\[
 x_p^{-2}\le\liminf_n W_{n,k_n}(p)^{1/n}\le\limsup_n\Bigl(\sum_{k\le k_n} W_{n,k}(p)\Bigr)^{1/n}\le x_p^{-2}.
\]
Both limits equal \(x_p^{-2}\).
\end{proof}

\begin{corollary}\label{cor:unweighted}
Let \(k_n\) be nonnegative integers with \(k_n\to\infty\) and \(k_n/n\to0\). Put \(a_{n,k}=|\{\pi\in\Av_n(1324):r(\pi)=k\}|\). Then
\[
 \lim_{n\to\infty}a_{n,k_n}^{1/n}
 =\lim_{n\to\infty}\left(\sum_{k=0}^{k_n}a_{n,k}\right)^{1/n}
 =\alpha^{-2}=4.802619145513\ldots,
\]
where \(\alpha\) is the unique root of \(\alpha^3-4\alpha^2+6\alpha-2=0\) in \((0,1)\). The same limits hold for the counts with exactly and at most \(k_n\) left-to-right minima, respectively.
\end{corollary}
\begin{proof}
At \(p=1\) the equation in Theorem~\ref{th:sparse} reduces to the stated cubic. Reverse complementation preserves avoidance and exchanges the record statistics, giving equality of the two corresponding counts for each \(n,k\).
\end{proof}

The rate \(4.802619\ldots\) is smaller than the known lower bound \(10.271012\) for \(L_{1324}\) \cite{bbep}. Thus restricting either record count to a growing sublinear range strictly lowers the exponential rate.

\Needspace{9\baselineskip}
\section{Involutions}\label{sec:inv}

An involution is determined by the points on and above its diagonal. A point above the diagonal contributes two entries, whereas a fixed point contributes one. We first cut off a set of reflected pairs, then bound the number of ways their values can interleave with those of the remaining involution.

Put \(b_n=|\{\pi\in\Av_n(1324):\pi=\pi^{-1}\}|\) and \(B(t)=\sum_{n\ge0}b_nt^n\), with \(b_0=1\). B\'ona, Homberger, Pantone and Vatter \cite[\S7]{bhpv} give the upper bound \(1/\rho<4.84\), where \(\rho\) is the smallest positive zero of \(1-5t+t^2-t^3\). Bean, Guttmann and Pantone \cite[Conjecture~3]{bgp} conjecture that \(b_n^{1/n}\to\sqrt{L_{1324}}\). We bound the limsup without assuming convergence.

\begin{theorem}\label{th:inv}
The involution series satisfies \(B(129/476)<\infty\). Consequently
\[
 \limsup_{n\to\infty} b_n^{1/n}\le \frac{476}{129}<3.69 .
\]
\end{theorem}

\subsection{Cutting the diagram at the diagonal}
For a nonempty avoiding involution, let \(d\ge0\) be maximal with \([1,d]^2\) empty. The square of side \(d+1\) first meets the diagram either at \((d+1,d+1)\), or in the pair \((i,d+1),(d+1,i)\), \(i\le d\). Put \(e=1\) in the fixed-point case and \(e=0\) in the pair case. Let \(\alpha\) be the pattern of the first \(d\) entries. Delete them, their reflections, and the fixed corner if present. Let \(\nu\) be the pattern of the remaining \(k=n-2d-e\) points. Standardizing a set of entries means replacing its positions and values by their respective ranks.

The word \(\alpha\) avoids \(1324\). The remaining diagram is symmetric and lies strictly above and to the right of the corner. Any \(213\) in it, preceded by a point of the first occupied square, would complete a \(1324\). Thus \(\nu\) is a \(213\)-avoiding involution. The ordered merge of the values of \(\alpha\) and \(\nu\) specifies the whole diagram. In fact assign these high values the ranks \(d+1+e,\ldots,n\) in the merge order. Place the chosen \(\alpha\)-values in its prescribed order at the first \(d\) positions and reflect. The remaining high positions and values are the same set, so \(\nu\) fills them uniquely. Restore the fixed point when \(e=1\). If \(e=0\), the least high value belongs to \(\alpha\).

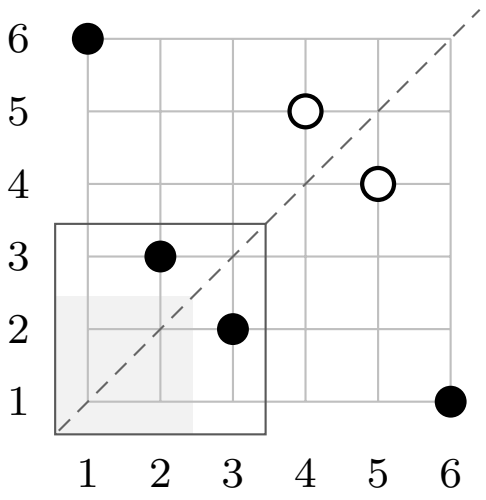
\begin{figure}[htbp]\centering
\begin{tikzpicture}[x=.48cm,y=.48cm]
\fill[black!5] (.55,.55) rectangle (2.45,2.45);
\draw[black!25,step=1] (1,1) grid (6,6);
\draw[densely dashed,black!60] (.6,.6)--(6.4,6.4);
\draw[black!65] (.55,.55) rectangle (3.45,3.45);
\foreach \i in {1,...,6}{\node[below,font=\scriptsize] at (\i,.48){\i};\node[left,font=\scriptsize] at (.48,\i){\i};}
\foreach \x/\y in {1/6,2/3,3/2,6/1}{\fill (\x,\y) circle (3pt);}
\foreach \x/\y in {4/5,5/4}{\fill[white] (\x,\y) circle (3pt);\draw[thick] (\x,\y) circle (3pt);}
\end{tikzpicture}
\caption{The first occupied square of \(632541\) is outlined. The shaded square of side two is empty. The open points form the residual involution \(\nu\).}\label{fig:inv}
\end{figure}

In Figure~\ref{fig:inv}, \(d=2,e=0\). The sequences \((6,3)\) and \((5,4)\) both have pattern \(21\). From bottom to top the merge reads \(\alpha,\nu,\nu,\alpha\), assigning \(3,6\) to \(\alpha\).

For \(r\ge1\) let \(U_r(s)\) count all \(1324\)-avoiders whose \(r\) smallest entries form a \(132\)-avoider, with \(s\) marking total length. Only words of length at least \(r\) occur. Put \(U_0=T\). We write \(\preceq\) for coefficientwise inequality.

\begin{lemma}\label{lem:merge}
The diagonal cut gives
\[
 B(t)\preceq1+(1+t)\left[T(t^2)+
 \sum_{k\ge1}(2t)^k\sum_{r\ge0}\binom{r+k-1}{r}U_r(t^2)\right].
\]
\end{lemma}
\begin{proof}
For \(k=0\) the merge is unique when possible. For \(k>0\) let \(r\) count the \(\alpha\)-values below the largest point of \(\nu\). They precede it, so any \(132\) among them would extend to \(1324\). Thus \(\alpha\) is counted by \(U_r\). The last of the first \(r+k\) merged values belongs to \(\nu\). Choosing \(r\) slots among the preceding \(r+k-1\) fixes the merge, even for \(r=0\). We drop the restriction on the least value for \(e=0\). By Simion and Schmidt \cite{ss}, as recorded in \cite[p.~89]{bhpv}, there are \(\binom{k}{\lfloor k/2\rfloor}\le2^k\) choices for \(\nu\). A reflected pair contributes \(t^2\), a point of \(\nu\) contributes \(t\), and summing over \(e\) gives \(1+t\). The initial \(1\) covers the empty involution.
\end{proof}

\subsection{Two deletions and a summable bound}
To control \(U_r\) in Lemma~\ref{lem:merge}, we record the deleted points in two cells.

A gridded domino is a \(1324\)-avoider supplied with a horizontal cut. The entries below the cut must avoid \(132\) and those above it must avoid \(213\). Either cell may be empty, and the cut is retained in the enumeration. Denote the counts with lower and upper sizes \(r,u\) by \(d_{r,u}\). Thus \(d_{r,0}=C_r=\binom{2r}{r}/(r+1)\). By \cite[Theorem~2, accepted version]{bbep}, the total number of dominoes of size \(m\) is
\begin{equation}\label{eq:domino}
 D_m=\sum_{r+u=m} d_{r,u}
 =\frac{2(3m+3)!}{(m+2)!(2m+3)!}.
\end{equation}

The first deletion leaves a \(213\)-avoiding suffix. To move its restriction back to the smallest values, let \(\phi\) take the reverse complement and then the inverse. The suffix becomes a \(132\)-avoiding prefix and then, since \(132\) is self-inverse, a \(132\)-avoiding set of smallest entries. Both operations preserve \(1324\)-avoidance. We can thus delete a second time.
\begin{lemma}\label{lem:deletions}
For \(r\ge1\),
\[
 U_r(s)\preceq C_rs^rT(s)+
 \sum_{u\ge1,\,v\ge0} s^{r+u}d_{r,u}\binom{u+v-1}{v}U_v(s).
\]
\end{lemma}
\begin{proof}
\emph{First deletion.} Call the \(r\) smallest entries low, and let \(u\) count high entries to the right of the first low entry. If \(u=0\), all low points come last. We choose the high permutation and a \(132\)-avoiding low pattern independently for an upper bound \(C_rs^r T(s)\). For \(u>0\) the selected high entries avoid \(213\), as the first low point would extend such a triple. They form a suffix of the high word. Keep their interleaving with the \(r\) low entries as a domino whose first point is low.

\emph{Second deletion.} Delete all \(r\) low points and apply \(\phi\) to the standardized remainder. The selected \(u\) high entries formed the final \(u\) positions before applying \(\phi\), so those positions become the \(u\) smallest values after reverse complementation and inversion. If \(\delta\) is the upper-cell pattern of the domino, their pattern is \(\phi(\delta)\). Let \(v\) count larger entries after the first of these \(u\) points. Again the selected \(v\) entries avoid \(213\). Delete the \(u\) smallest values and apply \(\phi\) once more. The resulting permutation belongs to the family counted by \(U_v\), also when \(v=0\).

\emph{Reconstruction.} Undo the second \(\phi\) to recover the standardized high word of the second deletion. Raise its entries by \(u\) and restore \(1,\ldots,u\) with pattern \(\phi(\delta)\). The high prefix is unchanged. The last \(v\) high entries interleave with the \(u\) low entries, starting with a low point, so there are at most \(\binom{u+v-1}{v}\) choices. Undo the first \(\phi\) and use the domino to reinsert \(1,\ldots,r\) among the final \(u\) high entries, raising all high values by \(r\). Their order is fixed and the upper pattern is already in the domino. This recovers the word uniquely. The factor \(s^{r+u}\) restores the deleted sizes. Multiplying by the choices of domino, interleaving and remainder and summing gives the inequality.
\end{proof}

For instance, take \(362145\) with \(r=2\). The low entries are \(2,1\). The high entries to their right are \(4,5\), so \(u=2\) and the retained domino is \(2134\) with a cut above rank \(2\). The two deletions, with standardization at each stage, are
\[
 362145\;\longrightarrow\;1423\;\xrightarrow{\phi}\;3124
 \;\longrightarrow\;12\;\xrightarrow{\phi}\;12.
\]
In the second deletion the low values are \(1,2\), and only the final \(4\) is high and follows them, so \(v=1\). To reverse the process, undo \(\phi\) on \(12\), raise its values to \(3,4\), and insert \(1,2\) with the recorded interleaving low, low, high after the leading \(3\). This recovers \(3124\). Undoing \(\phi\) gives \(1423\). Raising these four values by two gives \(3645\), and reinserting the domino's two low points before \(4,5\) recovers \(362145\).

The following estimate uses the fact that each deletion shortens the permutation.

\begin{lemma}\label{lem:mass}
Let \(s>0,\ T(s)<\infty,\ 0<\beta<1\), and put
\[
 S(s,\beta)=\sum_{r\ge1,\,u\ge0}
 d_{r,u}(s/\beta)^r\big(s/(1-\beta)\big)^u.
\]
If \(S(s,\beta)<1\), then \(U_r(s)\le T(s)\beta^r\) for all \(r\ge0\), and
\[
 \sum_{r\ge0}\beta^{-r}U_r(s)\le (1+S(s,\beta))T(s)<2T(s).
\]
\end{lemma}
\begin{proof}
Truncate each \(U_r\) at length \(N\). Induct on \(N\), simultaneously in \(r\). The assertion for \(r=0\) is immediate, and at \(N=0\) every other row vanishes. For \(r\ge1\) the remainder after the two deletions has length at most \(N-r-u<N\). Substitute the inductive bound \(T(s)\beta^v\) in Lemma~\ref{lem:deletions} and use \(\sum_{v\ge0}\binom{u+v-1}{v}\beta^v=(1-\beta)^{-u}\) for \(u\ge1\). Including \(d_{r,0}=C_r\), the truncated row is at most \(T(s)\beta^r S_r\), where
\[
 S_r=\sum_{u\ge0}d_{r,u}(s/\beta)^r\big(s/(1-\beta)\big)^u
 \le S(s,\beta)<1 .
\]
This closes the induction. Keep the sharper bound \(S_r\) for each positive row, sum it over \(r\), and pass to the limit by nonnegativity. Adding \(U_0=T\) proves the second inequality.
\end{proof}

\subsection{Unequal weights for the two cells}\label{sub:domino}

At the values of \(s,\beta\) used below, the larger of the two cell weights exceeds \(4/27\), the radius of \(\sum_m D_m t^m\) by \eqref{eq:domino}. We therefore retain both weights in the arch decomposition of Bevan et al.~\cite{bbep}.

\begin{lemma}\label{lem:twocell}
Let \(D(x,y)=\sum_{r,u\ge0}d_{r,u}x^ry^u\), and let \(P,Q\) be formal power series in \(x,y\) with zero constant terms satisfying
\begin{equation}\label{eq:positive}
 P=x\left(1+\frac P{1-Q}\right)^2,\qquad
 Q=y\left(1+\frac Q{1-P}\right)^2.
\end{equation}
Then, with \(a=P/(1-Q)\) and \(b=Q/(1-P)\),
\[
 D(x,y)=(1+a)(1+b)(1-ab).
\]
\end{lemma}
\begin{proof}
Write \(D=D(x,y)\). In each cell join consecutive ranks by an arch if the smaller rank comes first. Draw the arches above or below the line of positions according to the cell. By \cite[Propositions~3--4, accepted version]{bbep}, the arches on each side are noncrossing, each point starts at most one arch and ends at most one arch, and the forbidden configuration consists of two arches whose endpoints alternate beginning with the lower one.

Let \(A(v)\) count prefixes with no open upper arch, where \(v\) marks the open lower arches. Thus \(D=A(0)\). We give lower and upper points weights \(x\) and \(y\), respectively, in the decomposition of \cite[Proposition~5, equation~(2)]{bbep}. A last lower point can be isolated, start an arch, close the innermost open arch, or close it and start another. Writing \(A=A(v)\), these cases give \(xA,xvA,x(A-D)/v,x(A-D)\). At a last upper point trace back its chain of upper arches. For a chain of \(j\ge1\) vertices, including an isolated point when \(j=1\), there is a prefix before the chain and one in each of its \(j-1\) gaps. Upper arches cannot cross the chain. A lower arch opened before a gap cannot close in it, by the forbidden alternation. The prefixes can therefore be chosen independently, and their open lower arches add. Summing \(y^jA^j\) and including the empty prefix gives
\begin{equation}\label{eq:arch}
 A=\frac1{1-yA}+x(1+v)\left(A+\frac{A-D}{v}\right).
\end{equation}
Each coefficient in \(x,y\) is a polynomial in \(v\), and \(A-D\) is divisible by \(v\).

To eliminate \(v\), put
\[
 K(v,Y)=x(1+v)^2Y-v\left(Y-\frac1{1-yY}\right)-x(1+v)D .
\]
Then \(K(v,A(v))=0\). The equation \(K_Y(v,A(v))=0\), with the subscript denoting partial differentiation, has linear part \(x-v\), so it determines a unique series \(v=a\) with zero constant term. Differentiating the identity in \(v\) before substituting \(v=a\) gives \(K_v(a,A(a))=0\). Write \(Y=A(a)\). From \(K-aK_v=0\) we obtain \(x((1-a^2)Y-D)=0\), whence \(D=(1-a^2)Y\). Substituting for \(D\) in \(K_v=0\) and using \(K_Y=0\) gives
\[
 x(1+a)^2=1-\frac{1}{Y(1-yY)}
 =a\left(1-\frac{y}{(1-yY)^2}\right).
\]
Put \(b=yY/(1-yY)\), \(P=x(1+a)^2\), \(Q=y(1+b)^2\). Then \(P=a(1-Q)\) and \(Y=(1+b)/(1-P)\), giving \(Q=b(1-P)\). Thus \eqref{eq:positive} holds and \(1-a=(1-P)(1-ab)\). Substitution in \(D=(1-a^2)Y\) proves the formula. Iterating \eqref{eq:positive} from zero fixes one more total degree at each step, proving uniqueness.
\end{proof}

\begin{proof}[Proof of Theorem~\ref{th:inv}]
Take \(t=129/476\), \(s=t^2\), \(\beta=1-2t=109/238\). Thus \(x=s/\beta=16641/103768\) and \(y=s/(1-\beta)=129/952\). At \((\bar P,\bar Q)=(47/125,73/250)\) we have \(\bar a=\bar P/(1-\bar Q)=94/177\), \(\bar b=\bar Q/(1-\bar P)=73/156\) and
\[
 \bar P-x(1+\bar a)^2=\frac{3120051}{45152051000}>0,\qquad
 \bar Q-y(1+\bar b)^2=\frac{5401}{965328000}>0 .
\]
Both right sides in \eqref{eq:positive} are increasing on the rectangle from \((0,0)\) to \((\bar P,\bar Q)\). The iterates from zero stay in this rectangle, and their geometric expansions converge at each step. Since the coefficients are nonnegative and stabilize by total degree, every partial sum by degree of \(P,Q\) is bounded by the corresponding upper coordinate. Thus \(P,Q,a,b\) converge. The formula for \(D\) is now absolutely convergent and gives
\[
 D=1+a+b-ab(a+b+ab)\le1+\bar a+\bar b=2-\frac3{3068}.
\]
Removing the terms with empty lower cell gives \(S(s,\beta)=D-C(y)<1\), since \(C(y)\ge1\).

Since \(2/27-s=3845/6117552>0\), the bound \(27/2\) of \cite{bbep} suffices for \(T(s)<\infty\). Summing the nonnegative terms of Lemma~\ref{lem:merge} first over \(k\) gives \(\sum_{k\ge1}(2t)^k\binom{r+k-1}{r}=2t/\beta^{r+1}\). By Lemma~\ref{lem:mass},
\[
 B(t)\le 1+(1+t)T(s)\left(1+\frac{2t}{\beta}(1+S(s,\beta))\right)<\infty .
\]
Taking \(n\)-th roots in \(b_nt^n\le B(t)\) proves the assertion, since \(1/t=476/129=3.69-1/12900\). Appendix~\ref{app:stairs} gives domino counts (Table~\ref{tab:domino}) and rational checks.
\end{proof}

\paragraph{Use of artificial intelligence.}
OpenAI's ChatGPT assisted in developing and checking mathematical arguments, writing and running verification programs, reviewing the literature and drafting and revising the manuscript.

\appendix

\section{Three and four right-to-left maxima}\label{app:formulas}
Let \(A_k(t)\) count \(1324\)-avoiders with exactly \(k\) right-to-left maxima, by length. Write \(\av(132)\) for the class of \(132\)-avoiding permutations, including the empty permutation. For the formulas in Section~\ref{sub:twomaxima} we split at a whole window for \(k=3\), and at the overlap of the middle windows for \(k=4\). Appendix~\ref{app:computations} describes the certificate and enumeration checks.

\subsection{What the two sides share}\label{app:overlap}
Write the permutation as \(B_1M_1\cdots B_kM_k\), where \(M_1>\cdots>M_k\) are the right-to-left maxima. Its \(i\)th window \(W_i\) is the pattern of the entries preceding \(M_i\) and smaller than \(M_i\). A \(132\) in any window extends to \(1324\). Conversely, in an occurrence of \(1324\) replace its last entry by the largest entry in the suffix starting there. The first three entries now lie in a record window. Thus the windows must all belong to \(\av(132)\), and this suffices.

\key{Lengths of the overlaps.}
For each \(i<k\) retain the \(j_i\) smallest entries of \(W_i\) and append the next block. Writing \(\low_j\) for the pattern of the smallest \(j\) entries and \(\pre_j\) for that of the first \(j\), we require
\[
 0\le j_i\le\min(|W_i|,|W_{i+1}|),\qquad
 \low_{j_i}W_i=\pre_{j_i}W_{i+1}.
\]
Put \(h_i=|W_i|-j_i\) and \(b_{i+1}=|W_{i+1}|-j_i\). The same pair of words can occur with different overlaps. For \(W_1=W_2=1\), taking \(j_1=1\) gives \(132\), whereas \(j_1=0\) gives \(3412\).

To reconstruct the permutation, give every entry of \(W_1\) a distinct label. Carry surviving labels into the next prefix in position order and give new labels to the appended entries. Place \(M_i\) immediately after the block of labels introduced in \(W_i\). Assign the smallest values to \(W_k\) in its rank order, then the next value to \(M_k\). Continue backwards, assigning the group deleted at step \(i\) in its former rank order and then assigning \(M_i\). Each deleted group is above all the survivors, whose comparisons agree at the interface. The records decrease, and every ordinary entry lies below the record ending its block. Thus these are precisely the right-to-left maxima. We recover each window with no choice of ranks.

\key{The weight of a cut.}
Since \(132\) is self-inverse, inversion preserves the allowed words. It exchanges \(\pre_j\) and \(\low_j\), so reversing a chain and inverting every word exchanges \(h_i\) with \(b_{i+1}\) at that interface. For a permutation of length \(n\), counting the ordinary entries gives
\[
n-k=\begin{cases}
 |W_2|+h_1+b_3, & k=3,\\
 j_2+(h_1+h_2)+(b_3+b_4), & k=4.
 \end{cases}
\]
For \(k=3\) the common word is \(W_2\). For \(k=4\) it is \(\low_{j_2}W_2=\pre_{j_2}W_3\). Once this word is fixed, the conditions on the two sides involve disjoint choices. The inverse construction joins them uniquely. This includes empty windows, empty blocks and zero overlaps. Each common point contributes exactly one factor of \(t\).

\subsection{Growing a window by successive maxima}\label{app:growing}
Let \(u=C(t)\) count \(132\)-avoiders, with \(u(0)=1\). Put \(z=u-1\) and \(\eta=tu\). All series are formal. A nonempty \(s\in\av(132)\) splits at its largest entry with every left value above every right value. The two parts can be chosen freely, so \(u=1+tu^2\). Repeating the split on the right gives the unique sequence of skew components
\[
 s=(l_1\oplus1)\ominus\cdots\ominus(l_m\oplus1),\qquad m=d(s).
\]
Each \(l_i\) is a possibly empty \(132\)-avoider. Here \(\oplus1\) appends a maximum, and every earlier component exceeds every later one. Inversion reverses the sequence and inverts the \(l_i\). Put \(d(\nv)=0\).

\key{Legal sites.}
Let \(\El(s)\) be the words in \(\av(132)\) whose \(|s|\) smallest entries have pattern \(s\). Grow such a word by inserting its extra entries in increasing value order. A new maximum can be inserted exactly at a component boundary, including either end. Otherwise a smaller entry on the left and a larger one on the right form a \(132\) with it. Deleting the largest entry recovers the last step uniquely. Insertion after \(j\) components joins those components and the new maximum into one, giving \(m-j+1\) components.

Thus the series \(E_m\) for added entries obeys \(E_m=1+t\sum_{i=1}^{m+1}E_i\). Induction on the added degree shows uniqueness and independence of the internal words. Substitution gives \(E_m=u^{m+1}\). Define
\[
 F(s)=\sum_{j=0}^{|s|}u^{d(\pre_j s)},\qquad
 G(s)=\sum_{w\in\El(s)} t^{|w|-|s|}F(w).
\]
The first sum includes the empty prefix. The marked pairs \((W_1,j_1)\) leading to \(W_2=s\) have series \(uF(s)\), since \(W_1\) extends the selected prefix. For a fixed middle overlap \(s\), \(W_2\) can itself be any high extension of \(s\), giving \(uG(s)\). Reversing and inverting gives the second factor in each case. By the counts in Appendix~\ref{app:overlap},
\begin{align*}
 A_3&=t^3u^2 Q_F,& A_4&=t^4u^2 Q_G,&
 Q_J&=\sum_{s\in\av(132)} t^{|s|}J(s)J(s^{-1}).
\end{align*}
The normalizing factor \(u\) is outside \(F\), so \(uF\) is \(F_2\) of the paper and \(uG\) is \(L_2\) at weight \(p=1\) in Section~\ref{sub:sparse}.

\key{One distinguished component.}
The full prefix contributes \(u^m\). Every proper prefix ends with a prefix of \(l_{a+1}\) after \(a\) full components. Consequently
\[
 F(s)=u^m+\zsum u^a F(l_{a+1}),\qquad
 G(s)=h_m+\zsum g(a,b)F(l_{a+1}),
\]
where \(a,b\ge0\) count components before and after the chosen one. The second representation will follow by constructing \(h_m\) and \(g(a,b)\) from the insertion rule.

\subsection{Tracking the distinguished component}\label{app:component}
Let \(s'_j\) be obtained from \(s\) by inserting a maximum after \(j\) components. The first insertion gives \(G(s)=F(s)+t\sum_{j=0}^{m}G(s'_j)\). The new first component of \(s'_j\) has interior equal to the first \(j\) old components. In the formula for \(F\), this interior contributes the constant \(u^j\) and coefficients \(u^{i-1}\) for \(F(l_i)\), \(1\le i\le j\).

If \(j\le a\), the distinguished component remains separate, now with \(a-j+1\) predecessors. If \(j>a\), it belongs to the new first component, followed by \(m-j\) components. Substituting the proposed representation into the insertion rule therefore gives sufficient equations
\begin{align*}
 g(a,b)&=u^a\left(1+t\sum_{q=0}^b g(0,q)\right)
                  +t\sum_{i=1}^{a+1}g(i,b),\\
 h_m&=u^m+t\sum_{i=1}^{m+1}h_i+t\sum_{j=0}^{m}u^j g(0,m-j).
\end{align*}
These equations and the insertion rule determine their respective series degree by degree in \(t\). Substitution therefore proves the representation even if the \(F(l_i)\) are linearly dependent.

\key{The marked term.}
Put \(v=(1-t/(1-z))^{-1}\) and \(d_a=u^a(1+za)/(1-z)\). We have
\[
 d_a=u^a+t\sum_{i=1}^{a+1}d_i,\qquad
 1+t d_0\sum_{q=0}^{b}v^{q+1}=v^{b+1}.
\]
The first identity holds at \(a=0\), and subtracting consecutive equations reduces it to \(d_{a+1}-d_a=zu^a+td_{a+2}\), which follows from \(tu^2=z\). The second uses \(v-1=td_0v\). Hence \(g(a,b)=d_a v^{b+1}\).

\key{The constant term.}
Set \(H(x)=\sum_{m\ge0}h_mx^m\). The first and last terms in the equation for \(h_m\) together have series
\[
 R(x)=\frac{1}{1-ux}+\frac{v-1}{(1-ux)(1-vx)}
      =\frac{v(1-x)}{(1-ux)(1-vx)}.
\]
The middle term has series \(t(H(x)-h_0)/(x(1-x))\). Since \(\eta(1-\eta)=t\) and \(\eta\) has zero constant term, substituting \(x=\eta\) after clearing the denominator gives \(h_0=R(\eta)\). Thus
\[
 H(x)=\frac{x(1-x)R(x)-tR(\eta)}{x(1-x)-t}.
\]
The factor \(x-\eta\) cancels. The remaining kernel root is \(1-\eta=1/u\), so a denominator for \(H\) is \((1-ux)^2(1-vx)\).

\subsection{Pairing a word with its inverse}\label{app:inverse}
Each component contributes \(\eta\). Normalize its interior \(l\) by the weights \(t^{|l|}/u\), whose sum is one. Splitting the prefixes at the maximum gives \(F(l\,\max\,r')=F(l)+uF(r')\). Thus \(f=\sum_s t^{|s|}F(s)\) satisfies \(f=1+tuf+tu^2f\). The weighted mean of \(F(l)\) is
\[
 r=\frac{f}{u}=\frac{1}{u(1-tu-tu^2)}=\frac1{1-z-z^2}.
\]
For \(J=F,G\), write \(w_F(a,b)=u^a,\ w_G(a,b)=g(a,b)\) and let \(M_J(x)\) generate the conditional means at \(m\) components. Replacing each \(F(l_i)\) by \(r\) gives
\begin{align*}
 M_F(x)&=\frac1{1-ux}+\frac{rx}{(1-ux)(1-x)},\\
 M_G(x)&=H(x)+\frac{rxv(1-(1-z)ux)}{(1-z)(1-ux)^2(1-vx)}.
\end{align*}
The normalization is valid for formal series since \(u(0)=1\). Inversion is a length-preserving bijection, so it preserves the mean. Both \(J(s)\) and \(J(s^{-1})\) are affine in the respective values \(F(l_i)\) and \(F(l_i^{-1})\). Terms from distinct components factor. When both factors select the same component, its contribution is \(\sum_l t^{1+|l|}F(l)F(l^{-1})=tQ_F\), replacing \(\eta r^2\). Its position \((a,b)\) becomes \((b,a)\) under inversion. The other components contribute \(\eta^{a+b}\). Hence, with \(B_J=\sum_{m\ge0}\eta^m([x^m]M_J(x))^2\),
\[
 Q_J=B_J+(tQ_F-\eta r^2)I_J,\qquad
 I_J=\sum_{a,b\ge0}\eta^{a+b}w_J(a,b)w_J(b,a).
\]
Putting \(Y=\eta uv\) and summing the geometric series gives
\[
 I_F=(1-\eta u)^{-2},\qquad
 I_G=\left(\frac{v}{1-z}\left(\frac1{1-Y}+\frac{zY}{(1-Y)^2}\right)\right)^2 .
\]
First solve \(Q_F=(B_F-\eta r^2 I_F)/(1-tI_F)\), then substitute into \(Q_G\). The divisor has constant term one.

\key{An exact finite evaluation.}
Over \(\mathbb Q(z)\), the proper fractions \(M_F,M_G\) have coefficients of the forms \(a+b u^m\) and \((a'+b'm)u^m+e'v^m\), by partial fractions. Squaring gives respective denominators for the series of squared coefficients
\begin{align*}
 q_F(x)&=(1-x)(1-ux)(1-u^2x),\\
 q_G(x)&=(1-u^2x)^3(1-uvx)^2(1-v^2x).
\end{align*}
For \(j=0,1,2\), differentiating the geometric series gives denominator \((1-y)^{j+1}\) for \(\sum_{m\ge0}m^j y^m\). Both square series are proper. Thus the first \(n=\deg q_J\) squared coefficients, multiplied by \(q_J\) modulo \(x^n\), determine the numerator. We need three coefficients for \(F\) and six for \(G\). Evaluation at \(\eta\) gives \(B_J\).

\subsection{The two generating functions}\label{app:fractions}
Using \(t=z/(1+z)^2\) in the preceding expressions and cancelling common factors gives, with \(u=1+z\),
\[
 D_1=1-z-z^2,\qquad D_2=1-z-2z^2+z^4,\qquad
 D_3=1-z-3z^2+3z^4+z^5,
\]
\[
 \boxed{A_3(t)=\frac{(tu)^3P_3(z)}{D_1^3D_2}}\qquad
 \boxed{A_4(t)=\frac{(tu)^4P_4(z)}{D_1^5D_2^5D_3}} .
\]
Here \(P_3(z)=1-z+2z^3-z^4-2z^5+z^6+z^7\) and \(P_4(z)=\sum_{i=0}^{31}p_i z^i\) as in Table~\ref{tab:p}.
\begin{center}
\tablehead{tab:p}{Coefficients of \(P_4\) in increasing degree, read across each row.}
\small
\begin{tabular}{@{}crrrrrrrr@{}}
\toprule
\(i\)&\(p_i\)&\(p_{i+1}\)&\(p_{i+2}\)&\(p_{i+3}\)&\(p_{i+4}\)&\(p_{i+5}\)&\(p_{i+6}\)&\(p_{i+7}\)\\
\midrule
$0$&$1$&$-5$&$6$&$13$&$-64$&$55$&$277$&$-451$\\
$8$&$-802$&$1488$&$1729$&$-3187$&$-2918$&$5053$&$4139$&$-6052$\\
$16$&$-5027$&$5231$&$4806$&$-3126$&$-3296$&$1347$&$1608$&$-493$\\
$24$&$-619$&$146$&$198$&$-19$&$-43$&$-2$&$5$&$1$\\
\bottomrule
\end{tabular}
\end{center}
For a fixed word, each added degree allows finitely many extensions. The factor \(\eta^m\) bounds the number of contributing components at each degree. All final denominators are units at zero. The program \path{check/verify.py} evaluates the fractions in \(\mathbb Q(z)\) and checks them against the counts in Table~\ref{tab:layers} and the intervening rows.

\key{A separate count.}
Reverse complementation preserves \(1324\) and takes right maxima to left minima. In the transformed permutation a new maximum may follow exactly those prefixes avoiding \(132\), since any new \(1324\) ends at this maximum. Deleting it gives a unique parent.

Store the number of left minima and the longest \(132\)-avoiding prefix, recording entries by their intervals between successive record values. For insertion after a nonempty prefix, the first later entry above its minimum completes a new \(132\). Truncate just before this entry if it lies in the active prefix. See \path{check/INSERTION.md} for the full rule and proof.
\begin{center}
\tablehead{tab:layers}{Selected counts from insertion and the rational formulas.}
\begin{tabular}{@{}rrr@{}}
\toprule
\(n\)&\([t^n]A_3\)&\([t^n]A_4\)\\
\midrule
4&6&1\\
7&1,075&651\\
12&3,886,603&7,457,290\\
20&1,178,082,847,448&6,904,567,791,682\\
25&2,717,513,544,084,301&26,630,883,972,894,548\\
\bottomrule
\end{tabular}
\end{center}
The insertion counts agree with both formulas for \(0\le n\le25\).

\Needspace{9\baselineskip}
\section{Computational details}\label{app:computations}
\subsection{The matrix certificate}\label{app:matrix}
\key{Indexing for Theorem~\ref{th:growth}.}
In \eqref{eq:matrix}, order the \(63\) categories by ending \(C,P,I\), then by increasing \(\ell,m\), with \(\ell=m\) for \(P\). Number the states \(0,1,2,3,\top\) from zero, and the pairs lexicographically from zero. The incidence row for pairs numbered \(\alpha,\beta\) is \(25\alpha+\beta\). In a block, rows are \((\alpha_1,\alpha_2)\) and columns \((\beta_1,\beta_2)\), with the second copy varying fastest. Block row \((c,k')\) and column \((k,c')\) use \(W_{c,k}\) and \(W_{c',k'}\). The four blocks of \(V\) follow the order \(00,01,10,11\).

\key{Segment weights.}
Here \(u=u_0\) is the letter weight of Section~\ref{sub:truncation}. In Appendices~\ref{app:growing}--\ref{app:fractions}, \(u\) denoted \(C(t)\). For \(b\ge1\) independent geometric counts, the probability of a sum \(j<6\) is \(\binom{b+j-1}{j}(1-u)^b u^j\). Assign the remaining mass to six. For \(b=0\) the sum is zero. For a segment with \(g\ge2\) anchors and shared \(B\)-bit \(\epsilon\), there are \(g-2+\epsilon\) geometric counts after the initial one. Add \(\epsilon\) in each copy before capping. At \(g=2,\epsilon=1\), \((\ell,m)=(0,1)\) has conditional probability \((1-u)^2\) per copy. Include the shared bit mass once.

\begin{center}
\tablehead{tab:mass}{Sums of the integer tables after the tail bound and upward rounding.}
\begin{tabular}{@{}lrrrr@{}}\toprule
\((c,k)\)&00&01&10&11\\\midrule
Scale \(10^9\)&558163809&556867177&611279469&611279469\\\bottomrule
\end{tabular}
\end{center}
By Table~\ref{tab:mass}, each nonnegative contraction is bounded by the product of two table sums, at most \(373662589220921961<2^{63}\). Products with \(V\) use arbitrary precision. The minima of \(10^{18}V-GV\) in block order are \((A,A,D,D)\), where
\[
 A=251896594696932025358083,\qquad D=16594551999775354874850 .
\]
Substituting in the boundary terms of Lemma~\ref{lem:boundary} gives \(b_0<60\) and \(b_1<25\). The vector has
\[
 \sum_iV_i=17854995269047069,\qquad \min_iV_i=4687696696.
\]
Using \(1-\theta>3.53\cdot10^{-6}\) in the proof of Theorem~\ref{th:growth} now gives
\[
 T(u_0^2)<60+25\,\frac{17854995269047069}{4687696696\cdot3.53\cdot10^{-6}}<2.7\cdot10^{13}.
\]
\key{Reproduction.}
Extract \path{Numerical_Certificate.zip} and run \texttt{sh verify.sh matrix}. In a temporary copy, \path{matrix/verify_matrix.py} first rebuilds the tables, all \(16\) blocks and the residuals. Next \path{matrix/check_bound.py} reads these residuals and checks the boundary calculation. A second construction groups the four supplies and compares all block digests.

\key{SHA-256.} Digests for the archive and \path{matrix/global_witness2500.json}, in order.
\digest{323b9a9af5ce0cb92515ffd355f4221c608fff7261ffedd70c41023012504d87}
\digest{a930aeb554350facbacae5fb582516116f1d826dc1ec083cdc51b3fb721ff67b}

\subsection{Counts with a fixed number of maxima}\label{app:fixedcounts}
For \(k=1,2,3,4\), Table~\ref{tab:four} records the coefficients of the series \(A_k(t)\) defined in Section~\ref{sub:windows}. The counts in Appendix~\ref{app:fractions} can be checked both by inserting a maximum and by expanding the rational functions after \(z=t(1+z)^2\). The latter substitution gives, for any series \(F(z)\) and \(n>0\),
\[
 [t^n]F(z(t))=\frac1n\sum_{i=1}^n i[z^i]F(z)\binom{2n}{n-i}.
\]
\begin{center}
\tablehead{tab:four}{Numbers with exactly \(k\) right maxima.}
\begin{tabular}{@{}rrrrr@{}}\toprule
\(n\)&\(k=1\)&\(k=2\)&\(k=3\)&\(k=4\)\\\midrule
4&5&11&6&1\\
5&14&43&35&10\\
6&42&173&197&85\\
7&132&707&1,075&651\\
8&429&2,917&5,722&4,624\\
9&1,430&12,111&29,855&31,039\\
10&4,862&50,503&153,257&199,413\\
11&16,796&211,263&776,183&1,237,055\\
12&58,786&885,831&3,886,603&7,457,290\\\bottomrule
\end{tabular}
\end{center}
Direct enumeration and window recursion agree for every \(k\) through \(n=11\), including all \(3\,824\,112\) avoiders at length eleven. The window recursion agrees with insertion for \(0\le k\le4\) through \(n=12\). The complete insertion counts through \(n=25\) are in \path{check/counts.csv}.

\subsection{Checks for a growing number of maxima}\label{app:sparsechecks}
For the interval series \eqref{eq:interval} and the lower bounds \(H_j\) of Lemma~\ref{lem:witness}, \path{check/weighted.py} uses \(p=1/100,1/4,1,4,100\). It checks primitive Dyck paths through semilength nine, intervals through degree twelve in \(x\) and lower bounds for \(1\le j\le4\), \(2j\le n\le9\).

The independent program \path{check/sparse.py} tests \(97\,511\) choices of walks and marked slots through degree fourteen, including inadmissible choices. At heights \(0,1,-1,-1\) the last two arrivals are both permitted. It checks \eqref{eq:interval} and makes \(210\) coefficient comparisons for \(H_j\) at \(p=1/8,2/3,1,16/5,7,1/100,100\).

The polynomial in Corollary~\ref{cor:unweighted} has opposite signs at the following endpoints, giving
\[
 \frac{45631098730792363842}{10^{20}}<\alpha<
 \frac{45631098730792363843}{10^{20}}.
\]
Section~\ref{sub:sparse} passes to \(k_n\to\infty\), \(k_n=o(n)\) by locating the pole and appending a decreasing suffix of prescribed length.

\subsection{Staircase and domino checks}\label{app:stairs}
\key{Staircase griddings.}
For Proposition~\ref{prop:critical}, let \(g_n\) count admissible griddings and \(h_n\) those with no separated join. The counts in Table~\ref{tab:stairs} include only nonempty permutations. Cutting at every separated join gives the check \(g_n=h_n+\sum_{i=1}^{n-1} h_i g_{n-i}\).
\begin{center}
\tablehead{tab:stairs}{Admissible griddings before and after excluding separated joins.}
\begin{tabular}{@{}lrrrrrrrr@{}}\toprule
\(n\)&1&2&3&4&5&6&7&8\\\midrule
\(g_n\)&1&3&12&57&304&1762&10872&70441\\
\(h_n\)&1&2&7&32&170&994&6215&40856\\\bottomrule
\end{tabular}
\end{center}
The program \path{check/stairs.py} recovers both input lists, including all their cell assignments, from the permutation and cell sizes for the \(57\,516\) pairs of lists of total size at most eight. Substitution of \(77741150041/10^{12}\) in the degree-nine truncation of \(t(C-1)^2\) exceeds \(6701/10^7\) by more than \(4.62\cdot10^{-10}\).

\key{Two cells.}
In Table~\ref{tab:domino}, \(d_{r,m-r}\) counts cuts with \(r\) lower and \(m-r\) upper entries. Rows include both empty-cell possibilities. Their sums are given by \eqref{eq:domino}.
\begin{center}
\tablehead{tab:domino}{Dominoes by total size \(m\) and lower size \(r\).}
\begin{tabular}{@{}crrrrrrrr@{}}\toprule
\(m\backslash r\)&0&1&2&3&4&5&6&Total\\\midrule
3&5&6&6&5&&&&22\\
4&14&20&23&20&14&&&91\\
5&42&70&92&92&70&42&&408\\
6&132&252&373&424&373&252&132&1938\\\bottomrule
\end{tabular}
\end{center}
Direct enumeration of all horizontal cuts agrees with \eqref{eq:positive} and \eqref{eq:arch} for \(r+u\le10\). The two recursions agree for all \(325\) coefficients of total degree at most \(24\), including the constant term. See \path{data/domino.csv}. Direct generation of involutions and reconstruction from the diagonal cut agree through length twelve, with \(15\,272\) avoiders at length twelve.

\key{Rational comparisons.}
At \(t=129/476,\ s=t^2,\ \beta=109/238\) the program \path{check/domino.py} verifies the two strictly positive differences in the proof of Theorem~\ref{th:inv}, as well as
\[
  1-\bar a-\bar b=\frac{3}{3068},\qquad
  \frac2{27}-s=\frac{3845}{6117552},\qquad
  \frac{369}{100}-\frac{476}{129}=\frac1{12900}.
\]
\key{Running all checks.}
From the extracted archive run \texttt{sh verify.sh} with Python 3.10 or later, NumPy, SciPy, SymPy and a C++17 compiler. Use \texttt{sh verify.sh counts} for the enumerations alone. The README gives the tested versions and the optional comparison with the manuscript sources.

\bibliographystyle{abbrv}

\end{document}